\documentclass[11pt,a4paper]{article}

\usepackage[T1]{fontenc}
\usepackage{lmodern}
\usepackage[margin=26mm]{geometry}
\usepackage{amsmath,amssymb,amsthm,mathtools,bm}
\usepackage[stretch=25,shrink=25]{microtype}
\usepackage{graphicx,tikz}
\usetikzlibrary{arrows.meta,calc,decorations.pathreplacing}
\usepackage{needspace}
\usepackage{titlesec}
\usepackage[hidelinks,bookmarksnumbered]{hyperref}
\usepackage{bookmark}

\numberwithin{equation}{section}
\theoremstyle{plain}
\newtheorem{theorem}{Theorem}[section]
\newtheorem{corollary}[theorem]{Corollary}
\newtheorem{lemma}[theorem]{Lemma}
\newtheorem{proposition}[theorem]{Proposition}
\newtheorem{assumption}{Assumption}
\theoremstyle{remark}
\newtheorem{remark}[theorem]{Remark}

\newcommand{\E}{\mathbb{E}}
\newcommand{\R}{\mathbb{R}}
\newcommand{\dd}{\mathrm{d}}
\newcommand{\tnorm}[1]{\lvert\kern-0.25ex\lvert\kern-0.25ex\lvert #1 \rvert\kern-0.25ex\rvert\kern-0.25ex\rvert}
\newcommand{\Tnorm}[1]{\bigg\lvert\kern-0.25ex\bigg\lvert\kern-0.25ex\bigg\lvert #1 \bigg\rvert\kern-0.25ex\bigg\rvert\kern-0.25ex\bigg\rvert}
\makeatletter\newcommand{\keepwithlist}{\@beginparpenalty=10000}\makeatother

\allowdisplaybreaks

\title{\bfseries Weak error estimates for graded-mesh Euler methods of singular stochastic Volterra equations}
\author{%
  Diancong Jin\textsuperscript{1}\qquad Xinjie Dai\textsuperscript{2,*}\\[0.65em]
  \begin{minipage}{0.96\textwidth}
    \centering\small
    \textsuperscript{1}\,School of Mathematics and Statistics and Hubei Key Laboratory of Engineering Modeling\\
    and Scientific Computing, Huazhong University of Science and Technology, Wuhan 430074, China\\
    \href{mailto:jindc@hust.edu.cn}{\texttt{jindc@hust.edu.cn}}\\[0.55em]
    \textsuperscript{2}\,School of Mathematics and Statistics, Yunnan University, Kunming 650504, China\\
    \textsuperscript{*}\,Corresponding author\quad
    \href{mailto:dxj@ynu.edu.cn}{\texttt{dxj@ynu.edu.cn}}
  \end{minipage}%
}
\date{}
\hypersetup{pdfauthor={Diancong Jin and Xinjie Dai},pdftitle={Weak error estimates for graded-mesh Euler methods of singular stochastic Volterra equations}}

\begin{document}
\maketitle

\begin{abstract}
In this paper, we establish sharp weak error estimates for an Euler method applied to stochastic Volterra equations with state-dependent coefficients and singular drift and diffusion kernels \((t-s)^{-\alpha}\) and \((t-s)^{-\beta}\), where \(\alpha\in(0,1)\) and \(\beta\in(0,1/2)\). On the graded meshes \(t_n=T(n/N)^r\), \(0\le n\le N\), with grading exponent \(r\ge1\), we prove that the weak order at the terminal time is \(1-2\beta\), which is twice the strong order and depends on neither the drift singularity nor the grading exponent. Near the initial time, however, the drift singularity can reduce the accuracy, and the weak order uniformly over the mesh becomes \(\min\{2r(1-\alpha),1-2\beta\}\). The solution is in general neither Markovian nor a semimartingale, and the singular kernels blow up on the diagonal \(s=t\). Therefore, the classical approach based on the backward Kolmogorov equation and the local error expansions used for smooth kernels are not directly applicable, and it is difficult to properly capture the martingale cancellations in the weak error. We overcome these difficulties by interpolating between the exact and discretized kernels and combining Gaussian integration by parts with a two-parameter lifting. For fixed observation times, the lifted processes are semimartingales, and their Doob decompositions yield the required cancellations.


\end{abstract}

\section{Introduction}\label{sec:intro}

In this article, we consider the weak approximation of the stochastic Volterra equation (SVE) with singular kernels
\begin{equation}\label{eq:model}
 x(t)=x_0+\int_0^t(t-s)^{-\alpha}f(x(s))\,\mathrm{d}s
 +\int_0^t(t-s)^{-\beta}g(x(s))\,\mathrm{d}W(s),
 \quad t\in[0,T],
\end{equation}
where $x_0\in\mathbb{R}^d$ is deterministic, \(\alpha\in(0,1)\), and \(\beta\in(0,1/2)\). Here $W$ is a standard $m$-dimensional Brownian motion
on a complete filtered probability space
$(\Omega,\mathcal{F},\{\mathcal{F}_t\}_{0\le t\le T},\mathbb{P})$
satisfying the usual conditions. The drift coefficient $f\colon\mathbb R^d\to\mathbb R^d$ and diffusion coefficient $g\colon\mathbb R^d\to\mathbb R^{d\times m}$ have bounded continuous first and second derivatives and may themselves be unbounded.

The dependence of the kernels
on the time lag $t-s$ allows the SVE~\eqref{eq:model} to capture
memory effects in the underlying dynamics, while the singularity
of the kernels as $s\uparrow t$ can give rise to rough sample paths. These features, which can be difficult to capture simultaneously
within the framework of stochastic differential equations, make SVEs with singular kernels particularly suitable for modeling anomalous diffusion in statistical physics and rough volatility in mathematical finance (see, e.g.,~\cite{BFFG,ER,LLL,MN}).

\subsection{Motivation and related literature}\label{sec:motivation}

In statistical physics, different regimes of particle diffusion
are often distinguished by how the mean-squared displacement
$\mathbb{E}[|x(t)-x_0|^2]$ scales with time~\cite{LLL,MN}.
In mathematical finance, pricing European options with different
maturities involves evaluating the risk-neutral expectations of
their discounted payoffs~\cite{BFFG,ER}.
Motivated by these applications, we seek to approximate the map
$t\mapsto\mathbb{E}[\varphi(x(t))]$ uniformly at the nodes of a
time mesh $0=t_0<t_1<\cdots<t_N=T$, where $\varphi$ is a given
test function. Letting $X_n$ denote a numerical approximation to
$x(t_n)$ for $1\le n\le N$, we aim to bound the maximum weak error
\[
  \max_{1\le n\le N}
  \bigl|\mathbb{E}[\varphi(x(t_n))]
       -\mathbb{E}[\varphi(X_n)]\bigr|.
\]

Since the first positive grid point $t_1$ approaches zero as the
mesh is refined, controlling this maximum weak error requires
accounting for the possible loss of temporal regularity of the
solution to~\eqref{eq:model} near the initial time. More precisely, for $2\le p<\infty$, $x$ is H\"older continuous in $L^p(\Omega)$
with exponent $\min\{1-\alpha,1/2-\beta\}$ on $[0,T]$~\cite{LHH}.
When $\alpha>1/2+\beta$, the exponent improves from $1-\alpha$
to $1/2-\beta$ on every $[\delta,T]$ with $0<\delta<T$
\cite{DHS}. We therefore consider the graded mesh 
\begin{equation}\label{eq:graded-mesh}
  \mathcal{M}_r^N
  :=\bigl\{t_n=T(n/N)^r:0\le n\le N\bigr\},
  \qquad r\ge1,
\end{equation}
where $r$ is the grading exponent.
The mesh is uniform for $r=1$, whereas for $r>1$ the nodes
cluster near $t=0$.
To approximate the solution of~\eqref{eq:model} on
$\mathcal{M}_r^N$, we use the Euler method defined by $X_0=x_0$ and
\begin{equation}\label{eq:EM}
  X_n\mathrel{:=}x_0+
  \sum_{j=0}^{n-1}f(X_j)
  \int_{t_j}^{t_{j+1}}(t_n-s)^{-\alpha}\,\mathrm{d}s
  +\sum_{j=0}^{n-1}(t_n-t_j)^{-\beta}g(X_j)\Delta W_j,
\end{equation}
where $1\le n\le N$ and $\Delta W_j:=W(t_{j+1})-W(t_j)$. Here, the drift weights can be computed in closed
form, and the stochastic sum requires only Brownian increments.

The strong convergence of Euler methods for SVEs with singular kernels has been studied
in, e.g.,~\cite{AK,LHH,RTY}, and the Euler method~\eqref{eq:EM} converges strongly with order
$1/2-\beta$ at $T$~\cite{DHS}. Concerning weak convergence, Euler methods have
been shown to converge with order one for SVEs with smooth, nonsingular kernels~\cite{BF}.
For singular kernels, the weak order may depend on how the
stochastic convolution is simulated.
To illustrate this dependence, consider the iterated It\^o integral 
\[
  \int_0^T\left(\int_0^t(t-s)^{H-1/2}\,\mathrm{d}B(s)\right)
  \,\mathrm{d}B(t), \qquad H\mathrel{:=}1/2-\beta,
\]
in the rough Stein--Stein model, where $B$ is a scalar Brownian
motion. Suppose that the inner integral and $B$ are sampled jointly
and exactly at the nodes of a uniform mesh. The left-endpoint rule
for the outer integral then has a weak error of $\mathcal{O}(N^{-2H})$ for
$\varphi\in C^3_{\mathrm{pol}}(\mathbb{R})$ and of $\mathcal{O}(N^{-(H+1/2)})$ for
$\varphi\in C^k_{\mathrm{pol}}(\mathbb{R})$ with $k\ge2+1/(2H)$~\cite{BFN}.
For polynomial payoffs~\cite{FSW} and, more generally, for
$\varphi\in C^5_{\mathrm{pol}}(\mathbb{R})$~\cite{BJP}, the bound
improves to $\mathcal{O}(N^{-\min\{3H+1/2,1\}})$ for $H\ne1/6$ and
$\mathcal{O}(N^{-1}\log N)$ for $H=1/6$. For quadratic payoffs, the weak order is one for all
$H\in(0,1/2)$~\cite{BHT}. Hybrid schemes retain the exact kernel
near the singularity and use a constant weight on each remaining
interval. Taking the root mean square of the kernel on each such
interval preserves the variance of the inner integral at every
node~\cite{HJMS} and hence, by It\^o's isometry, the first-order
rate. Interval averages minimize the mean-square error of the inner
integral~\cite{BLP} but, like left-endpoint weights, can reduce
the weak order for quadratic payoffs to $2H=1-2\beta$~\cite{Gas}.

The weak error results above for singular kernels concern stochastic integrals whose
integrands are functions of an explicitly given Gaussian Volterra process. In contrast, the
solution of~\eqref{eq:model} is in general not Gaussian and appears in both singular integrals
through $f$ and $g$, so that the error of $X_j$ contributes to the errors of all later
approximations $X_n$, $n>j$. Moreover, the Euler method~\eqref{eq:EM} evaluates the diffusion
kernel at the left endpoint of each mesh interval, and its weak order cannot exceed $1-2\beta$
in general, even for quadratic test functions.
Our main result quantifies how the singularities of the drift
and diffusion kernels affect the weak error.
Under Assumption~\ref{ass:main}, Theorem~\ref{thm:main} yields
\[
  \bigl|\mathbb{E}[\varphi(x(t_n))]-\mathbb{E}[\varphi(X_n)]\bigr|
  \le C\left(\frac{t_n^{2(1-\alpha)}}{n}
          +\left(\frac{t_n}{n}\right)^{1-2\beta}\right),
  \qquad 1\le n\le N,
\]
where $C$ is independent of $n$ and $N$.
At the terminal time $t_N=T$, the Euler method therefore converges
weakly with order $1-2\beta$ for every admissible $\alpha$, twice
the corresponding strong order of $1/2-\beta$.

The uniform weak convergence order, however, may depend on
both the singularity exponent $\alpha$ of the drift kernel
and the grading exponent $r$.
Substituting $t_n=T(n/N)^r$ into the pointwise weak error estimate and
taking the maximum over $1\le n\le N$, we obtain the uniform
weak error bound in Corollary~\ref{cor:grade},
\[
  \max_{1\le n\le N}
  \bigl|\mathbb{E}[\varphi(x(t_n))]-\mathbb{E}[\varphi(X_n)]\bigr|
  \le C N^{-\min\{2r(1-\alpha),\,1-2\beta\}}.
\]
Consequently, the smallest grading exponent for which this
bound guarantees the terminal weak order uniformly over the
mesh is $r_*=\max\{1,(1/2-\beta)/(1-\alpha)\}$. In particular, a uniform mesh suffices when $\alpha\le1/2+\beta$,
whereas for $\alpha>1/2+\beta$, the above estimate recovers
the terminal weak order uniformly over the mesh provided that
$r\ge(1/2-\beta)/(1-\alpha)$. We will show in Remark~\ref{rem:sharp}, by means of a
two-dimensional example, that the pointwise weak error bound is attained up to a constant at
every positive grid point. Therefore, under Assumption~\ref{ass:main}, neither the terminal
order nor the uniform order can be improved in general, and $r_*$ is the smallest grading
exponent for which the two orders coincide.

\subsection{Difficulties and proof strategy}

Establishing these weak error bounds presents three main analytical difficulties. First, because the solution of \eqref{eq:model} is neither Markovian nor a semimartingale, the classical backward Kolmogorov PDE approach is not directly applicable. Moreover, the diagonal singularities of $(t-s)^{-\alpha}$ and $(t-s)^{-\beta}$ preclude the direct application of the path-space lifting and local error expansions in \cite{BF}, whereas the singular path-dependent PDE approaches in \cite{BJP,VZ} require regularity of $f$, $g$, and $\varphi$ beyond the assumed $C^2$ regularity. Second, when $\alpha > 1/2 + \beta$, the drift kernel induces an initial singularity near $t = 0$ \cite{DHS}, whose interaction with the rough fluctuations of the state-dependent diffusion has to be controlled. Third, when $g$ is state-dependent, applying Malliavin integration by parts to improve the strong diffusion rate $1/2-\beta$ to the weak rate $1-2\beta$ produces products of Malliavin derivatives and nonadapted coefficients along the non-semimartingale Volterra dynamics, for which the martingale cancellations needed to close the stochastic estimates are not directly available.

To overcome these difficulties, we combine kernel interpolation, Gaussian integration by parts, and two-parameter lifting to represent and analyze the weak error. Specifically, for fixed $t_n \in \mathcal{M}_{r}^{N}$ and $M \ge 1$, we rewrite \eqref{eq:EM} on the nested mesh $\mathcal{M}_{r}^{NM} \cap [0, t_n] = \{s_i\}_{i=0}^{nM}$ with weights $A_{ij}(0)$ and $B_{ij}(0)$. Let $A_{ij}(1)$ and $B_{ij}(1)$ be the weights of the Euler method on this nested mesh, and let $A_{ij}(\theta)$ and $B_{ij}(\theta)$, $\theta \in [0, 1]$, be the linear interpolations between the two sets of weights. Setting $\delta_j \mathrel{:=} s_{j+1} - s_j$ and $\xi_j \mathrel{:=} \delta_j^{-1/2}(W(s_{j+1}) - W(s_j))$, we define $Z_0(\theta) \mathrel{:=} x_0$ and
\begin{equation}\label{eq:intro_sys}
 Z_i(\theta) \mathrel{:=} x_0 + \sum_{j=0}^{i-1} A_{ij}(\theta) f(Z_j(\theta))
 + \sum_{j=0}^{i-1} \sqrt{\delta_j} B_{ij}(\theta) g(Z_j(\theta)) \xi_j,
 \qquad 1 \le i \le nM,
\end{equation}
so that $Z_{nM}(0) = X_n$ pathwise and $Z_{nM}(1) \to x(t_n)$ in $L^2(\Omega)$ as $M \to \infty$. Applying the fundamental theorem of calculus with respect to $\theta$ gives
\[
 \E[\varphi(x(t_n)) - \varphi(X_n)]
 = \lim_{M \to \infty} \int_0^1 \E\big[D\varphi(Z_{nM}(\theta))\partial_\theta Z_{nM}(\theta)\big]\dd\theta.
\]
Differentiating \eqref{eq:intro_sys} with respect to $\theta$ yields $\partial_\theta Z_0(\theta) = 0$ and, for $1 \le i \le nM$,
\[
 \partial_\theta Z_i(\theta)
 = \sum_{j=0}^{i-1} \partial_\theta A_{ij}(\theta) f(Z_j(\theta))
 + \sum_{j=0}^{i-1} \sqrt{\delta_j} \partial_\theta B_{ij}(\theta) g(Z_j(\theta)) \xi_j
 + \sum_{k=0}^{i-1} \Lambda_k^i(\theta) \partial_\theta Z_k(\theta),
\]
where $\Lambda_k^i(\theta)$ are the linearized transition matrices defined in \eqref{eq:Lambda}.

To handle the singularities in the drift kernel and at the initial time, we split $\sum_{j=0}^{i-1}\partial_\theta A_{ij}(\theta) f(Z_j(\theta))$ into $\big(\sum_{j=0}^{i-1}\partial_\theta A_{ij}(\theta)\big) f(Z_i(\theta))$, which vanishes at $i = nM$, and a sum involving the differences $f(Z_i(\theta)) - f(Z_j(\theta))$. We then iteratively extract the rough diffusion fluctuations from the state increments $Z_i(\theta) - Z_j(\theta)$, expressing these fluctuations as linear combinations of $\xi_0,\dots,\xi_{i-1}$ with random coefficients (see Lemma~\ref{lem:inc_alg}). For $s_i\ge\varepsilon>0$, the drift remainder satisfies $\|R_{ij}(\theta)\|_4 \le C_\varepsilon(s_i-s_j+h_n)$ uniformly in $M$ and $\theta$ (see \eqref{eq:R_bound} in Lemma~\ref{lem:P_rem}). We then propagate these drift terms through the deterministic drift kernel alone to define $P_i(\theta)$, and Lemma~\ref{lem:decomp} gives
\[
 \partial_\theta Z_i(\theta) = P_i(\theta) + \sum_{j=0}^{i-1} Q_{i,j}(\theta)\xi_j,
 \qquad 1 \le i \le nM.
\]
This decomposition separates the drift remainder $P_i(\theta)$ from the sum of Gaussian increments, and we will prove in Section~\ref{subsec:drift_rem} that $P_{nM}(\theta)$ satisfies the drift bound $\mathcal{O}(t_n^{2(1-\alpha)}/n)$.

For the stochastic sum $\sum_{j=0}^{nM-1} Q_{nM,j}(\theta)\xi_j$, we apply Gaussian integration by parts to obtain
\[
\begin{aligned}
 &\E\bigg[D\varphi(Z_{nM}(\theta)) \sum_{j=0}^{nM-1} Q_{nM,j}(\theta)\xi_j\bigg] \\
 &= \sum_{j=0}^{nM-1} \E\Big[D^2\varphi(Z_{nM}(\theta)) : \big(\nabla_{\xi_j} Z_{nM}(\theta)\big) Q_{nM,j}(\theta)^\top + D\varphi(Z_{nM}(\theta)) \operatorname{div}_{\xi_j} Q_{nM,j}(\theta)\Big],
\end{aligned}
\]
where $\nabla_{\xi_j}$ and $\operatorname{div}_{\xi_j}$ denote the Jacobian and row-wise divergence with respect to $\xi_j$, and $:$ denotes the Frobenius inner product. This identity is the finite-dimensional counterpart of Malliavin integration by parts \cite[Lemma~1.2.2 and (1.31)]{Nualart}. To estimate the resulting coupling between $\nabla_{\xi_j} Z_{nM}(\theta)$ and $Q_{nM,j}(\theta)$, we introduce a two-parameter lift, which is a discrete counterpart of the construction in~\cite{VZ} and keeps the kernel evaluation index fixed while allowing the upper summation limit to vary. This lift provides an adapted formulation with local one-step recursions for the lifted coupling terms (see Section~\ref{subsec:lift}). We then recover the martingale cancellations at each step through a Doob decomposition and obtain the diffusion bound $\mathcal{O}((t_n/n)^{1-2\beta})$ in Section~\ref{subsec:prop}.

The paper is organized as follows. Section~\ref{sec:results} introduces the notation and standing assumptions, presents the pointwise and uniform weak error bounds, and demonstrates their sharpness. Section~\ref{sec:interp} derives the weak error representation via nested-mesh interpolation, decomposes the resulting interpolation derivative, and introduces the two-parameter lift. Section~\ref{sec:proofs} proves the pointwise weak error bound. The proofs of Lemmas~\ref{lem:inc_alg}, \ref{lem:mesh}--\ref{lem:weights}, and \ref{lem:row_ops} are provided in Appendix~\ref{app:proofs}.

\section{Main results} \label{sec:results}

\paragraph{Notation}
Throughout the paper, $|\cdot|$ denotes the Euclidean norm on $\R^d$ and the Frobenius norm on matrices. For $p \in [2,\infty)$, we write $\|Y\|_p := (\E[|Y|^p])^{1/p}$ for the $L^p(\Omega)$ norm of a random vector or matrix $Y$. For differentiable $f: \R^d \to \R^d$, the Jacobian $Df(x) \in \R^{d\times d}$ has entries $(Df(x))_{ab} = \partial_{x_b}f_a(x)$, while for scalar $\varphi: \R^d \to \R$, $D\varphi(x) \in \R^{1\times d}$ is treated as a row vector. For $A, B \in \R^{d\times d}$, we write $A : B := \operatorname{tr}(A^\top B)$, and for $f \in C^2(\R^d;\R^d)$ we define $D^2f(x) : S \in \R^d$ componentwise by $(D^2f(x) : S)_a := D^2f_a(x) : S$ ($1 \le a \le d$). Generic positive constants independent of mesh indices, $N$, $M$, and $\theta \in [0,1]$ are denoted by $C$ and may vary from line to line.

We impose the following conditions on the coefficients $f$, $g$ and on the test function.

\begin{assumption}\label{ass:main}
The drift $f: \R^d \to \R^d$ and each column $g_\nu: \R^d \to \R^d$ ($1 \le \nu \le m$) of $g = (g_1,\dots,g_m)$ belong to $C^2(\R^d;\R^d)$ and have bounded first and second partial derivatives.
The test function $\varphi$ belongs to $C^2_{\mathrm{pol}}(\R^d)$, i.e., $\varphi\in C^2(\R^d;\R)$ and $|\varphi(x)|+|D\varphi(x)|+|D^2\varphi(x)|\le C(1+|x|^{q_0})$ for some $C>0$, $q_0\ge1$ and all $x\in\R^d$.
\end{assumption}

The coefficients $f$ and $g$ need not be bounded, but they are globally Lipschitz continuous and satisfy $|f(x)| + |g(x)| \le C(1 + |x|)$. Hence equation \eqref{eq:model} has a unique adapted strong solution $\{x(t)\}_{t\in[0,T]}$ with $\sup_{0\le t\le T} \|x(t)\|_p < \infty$ for all $p \in [2,\infty)$ \cite[Theorems~2.5--2.6]{LHH}.

\begin{theorem}[Pointwise weak error]\label{thm:main}
Let Assumption~\ref{ass:main} hold. Then there exists a constant $C > 0$, independent of $N$ and $n$, such that, for $1 \le n \le N$, the {Euler method} \eqref{eq:EM} on $\mathcal{M}_{r}^{N}$ satisfies
\begin{equation}\label{eq:gpoint}
 \big|\E[\varphi(x(t_n)) - \varphi(X_n)]\big|
 \le C\left(\frac{t_n^{2(1-\alpha)}}{n} + \Big(\frac{t_n}{n}\Big)^{1-2\beta}\right).
\end{equation}
In particular,
\begin{equation}\label{eq:terminal}
 \big|\E[\varphi(x(T)) - \varphi(X_N)]\big|
 \le C N^{-(1 - 2\beta)}.
\end{equation}
\end{theorem}

Thus no order reduction occurs at $t = T$, even on uniform meshes. Maximizing \eqref{eq:gpoint} over $1 \le n \le N$ yields the following uniform bound.

\begin{corollary}[Uniform weak error]\label{cor:grade}
Let Assumption~\ref{ass:main} hold. Then there exists a constant $C > 0$, independent of $N$, such that
\begin{equation}\label{eq:gweak}
 \max_{1 \le n \le N} \big|\E[\varphi(x(t_n)) - \varphi(X_n)]\big|
 \le C N^{-\min\{2r(1-\alpha), 1 - 2\beta\}}.
\end{equation}
\end{corollary}

\begin{proof}
Substituting $t_n = T(n/N)^r$ into \eqref{eq:gpoint}, we see that the first term is monotone in $n$, with maximum $T^{2(1-\alpha)}N^{-\min\{2r(1-\alpha),1\}}$. The second attains its maximum $T^{1-2\beta}N^{-(1-2\beta)}$ at $n=N$, since $r\ge1$. Combining these bounds and using $1-2\beta<1$, we obtain \eqref{eq:gweak}.
\end{proof}

In particular, the uniform mesh ($r = 1$) yields the order $\min\{2(1-\alpha), 1 - 2\beta\}$, and the order $1 - 2\beta$ holds uniformly over all nodes whenever
\begin{equation}\label{eq:grade}
 r \ge r_* := \max\!\left\{ 1, \frac{1/2 - \beta}{1 - \alpha} \right\}.
\end{equation}

\begin{remark}[Sharpness]\label{rem:sharp}
For $h_k := t_k-t_{k-1}$, convexity of $u\mapsto u^r$ gives
\begin{equation}\label{eq:coarse_steps}
 \frac{t_k}{k} \le h_k \le \frac{r t_k}{k}, \qquad 1 \le k \le N.
\end{equation}
Take $d=2$, $m=1$ and $x_0=0$. Set $f(u,v)=(1,u)^\top$, $g(u,v)=(1,0)^\top$ and $\varphi(u,v)=u^2+v$.
Denote $x(t)=(U(t),V(t))^\top$ and $X_j=(U_j,V_j)^\top$.
Exact integration of the drift kernel in \eqref{eq:EM} gives $\E U_j=\E U(t_j)=a(t_j)$ with $a(t):=t^{1-\alpha}/(1-\alpha)$.
Since $a(s)-a(t_j)=\int_{t_j}^s u^{-\alpha}\dd u\ge t_n^{-\alpha}(s-t_j)$ for $t_j\le s\le t_n$,
\begin{equation}\label{eq:lb_drift}
 \E[V(t_n)-V_n]
 = \sum_{j=0}^{n-1}\int_{t_j}^{t_{j+1}} (t_n-s)^{-\alpha}\big[a(s)-a(t_j)\big]\dd s \ge \frac{t_n^{-2\alpha}}{2}\sum_{k=1}^n h_k^2
 \ge \frac{t_n^{2(1-\alpha)}}{2n},
\end{equation}
where the last step uses the Cauchy--Schwarz inequality.
Since $\E U(t_n)=\E U_n=a(t_n)$, It\^o's isometry identifies $\E[U(t_n)^2-U_n^2]$ with the error of the left-endpoint rule for the increasing function $s \mapsto (t_n-s)^{-2\beta}$. Keeping only the last interval gives
\begin{equation}\label{eq:lb_diff}
 \E[U(t_n)^2-U_n^2] \ge \int_0^{h_n}\big(s^{-2\beta}-h_n^{-2\beta}\big)\dd s
 = \frac{2\beta}{1-2\beta}h_n^{1-2\beta}.
\end{equation}
By \eqref{eq:coarse_steps}, the sum of these lower bounds matches \eqref{eq:gpoint} up to constants at every node.
At $n=1$ and $n=N$, respectively, \eqref{eq:lb_drift} and \eqref{eq:lb_diff} give lower bounds of orders $N^{-2r(1-\alpha)}$ and $N^{-(1-2\beta)}$.
Thus the terminal and uniform orders are optimal over this class, and $r_*$ in \eqref{eq:grade} is minimal.
\end{remark}

\section{Weak error decomposition and two-parameter lifting}\label{sec:interp}

We interpolate between the quadrature weights of \eqref{eq:EM} on the graded mesh \eqref{eq:graded-mesh} and those on a nested refinement.
Gaussian integration by parts then yields a decomposition of the weak error.
To analyze the term involving $D^2\varphi$, we introduce a two-parameter lift that allows us to vary the upper limit of summation while keeping the observation time fixed.

\subsection{Nested graded meshes and kernel interpolation}\label{subsec:setup}

Fix $n \in \{1,\dots,N\}$ and an integer $M \ge 1$. We refine $\mathcal{M}_{r}^{N}$ on $[0, t_n]$ by the nested graded mesh
\begin{equation}\label{eq:fine_mesh}
\mathcal{M}_{r}^{NM} \cap [0, t_n] = \Big\{s_i \mathrel{=} T\Big(\frac{i}{NM}\Big)^r : 0 \le i \le nM\Big\},
\end{equation}
so that $s_{kM} = t_k$ for $0 \le k \le n$. Let $\delta_j := s_{j+1} - s_j$, $0 \le j < nM$, be the fine step sizes, and let $\widehat{s}_i := t_{\lfloor i/M\rfloor}$ be the coarse node at or immediately to the left of $s_i$. By convexity of $u \mapsto u^r$, the fine step sizes are nondecreasing, so that $\delta_j \le \delta_{nM-1} \le h_n$. Moreover, setting $w := 1/(j+1)$, we have
\begin{equation}\label{eq:steps}
 \frac{\delta_{j+1}}{\delta_j}
 = \frac{\int_0^1 (1 + wu)^{r-1}\dd u}{\int_0^1 (1 - wu)^{r-1}\dd u}
 \le \frac{\delta_1}{\delta_0} = 2^r - 1,
 \qquad 0 \le j \le nM - 2,
\end{equation}
since the quotient of integrals is nondecreasing in $w \in (0,1]$. The particular case $M = 1$ implies that the coarse step sizes $h_k$ satisfy the same bound.

We now interpolate between the coarse and the fine scheme on the index set of \eqref{eq:fine_mesh}. For $0 \le j < i \le nM$, the fine weights are
\begin{equation*}
 A_{ij}(1) := \int_{s_j}^{s_{j+1}} (s_i - u)^{-\alpha} \dd u, \qquad
 B_{ij}(1) := (s_i - s_j)^{-\beta}.
\end{equation*}
To express the coarse weights on the fine index set, let $\ell := \lfloor j/M \rfloor$, so that $s_j \in [t_\ell, t_{\ell+1})$ and $\widehat{s}_j = t_\ell$, and define
\[
 A_{ij}(0) :=
 \begin{cases}
 \dfrac{\delta_j}{h_{\ell+1}} \displaystyle\int_{t_\ell}^{t_{\ell+1}} (\widehat{s}_i - u)^{-\alpha} \dd u, & \widehat{s}_j < \widehat{s}_i, \\[10pt]
 0, & \widehat{s}_j = \widehat{s}_i,
 \end{cases}
 \quad
 B_{ij}(0) :=
 \begin{cases}
 (\widehat{s}_i - \widehat{s}_j)^{-\beta}, & \widehat{s}_j < \widehat{s}_i, \\[4pt]
 0, & \widehat{s}_j = \widehat{s}_i.
 \end{cases}
\]
All weights vanish for $j \ge i$. For $\theta \in [0,1]$, we set
\begin{equation*}
 A_{ij}(\theta) := (1 - \theta) A_{ij}(0) + \theta A_{ij}(1), \qquad
 B_{ij}(\theta) := (1 - \theta) B_{ij}(0) + \theta B_{ij}(1),
\end{equation*}
whose $\theta$-derivatives $\dot{A}_{ij} := A_{ij}(1) - A_{ij}(0)$ and $\dot{B}_{ij} := B_{ij}(1) - B_{ij}(0)$ do not depend on $\theta$.

The $\R^m$-valued standardized increments defined by
\begin{equation*}
 \xi_j := \delta_j^{-1/2} \big(W(s_{j+1}) - W(s_j)\big), \qquad 0 \le j < nM,
\end{equation*}
are i.i.d.\ standard Gaussian random vectors. We collect them into the $\R^{m\times nM}$-valued random matrix $\bm{\xi} := (\xi_0,\dots,\xi_{nM-1})$ and let $\mathcal{G}_i := \sigma(\xi_j : 0 \le j < i)$ for $0 \le i \le nM$. For $\theta \in [0,1]$, the $\R^d$-valued interpolated states $Z_i(\theta)$ are defined by $Z_0(\theta) := x_0$ and
\begin{equation}\label{eq:sys}
 Z_i(\theta) := x_0 + \sum_{j=0}^{i-1} A_{ij}(\theta) f(Z_j(\theta))
 + \sum_{j=0}^{i-1} \sqrt{\delta_j} B_{ij}(\theta) g(Z_j(\theta)) \xi_j,
 \qquad 1 \le i \le nM,
\end{equation}
so that each $Z_i(\theta)$ is $\mathcal{G}_i$-measurable.

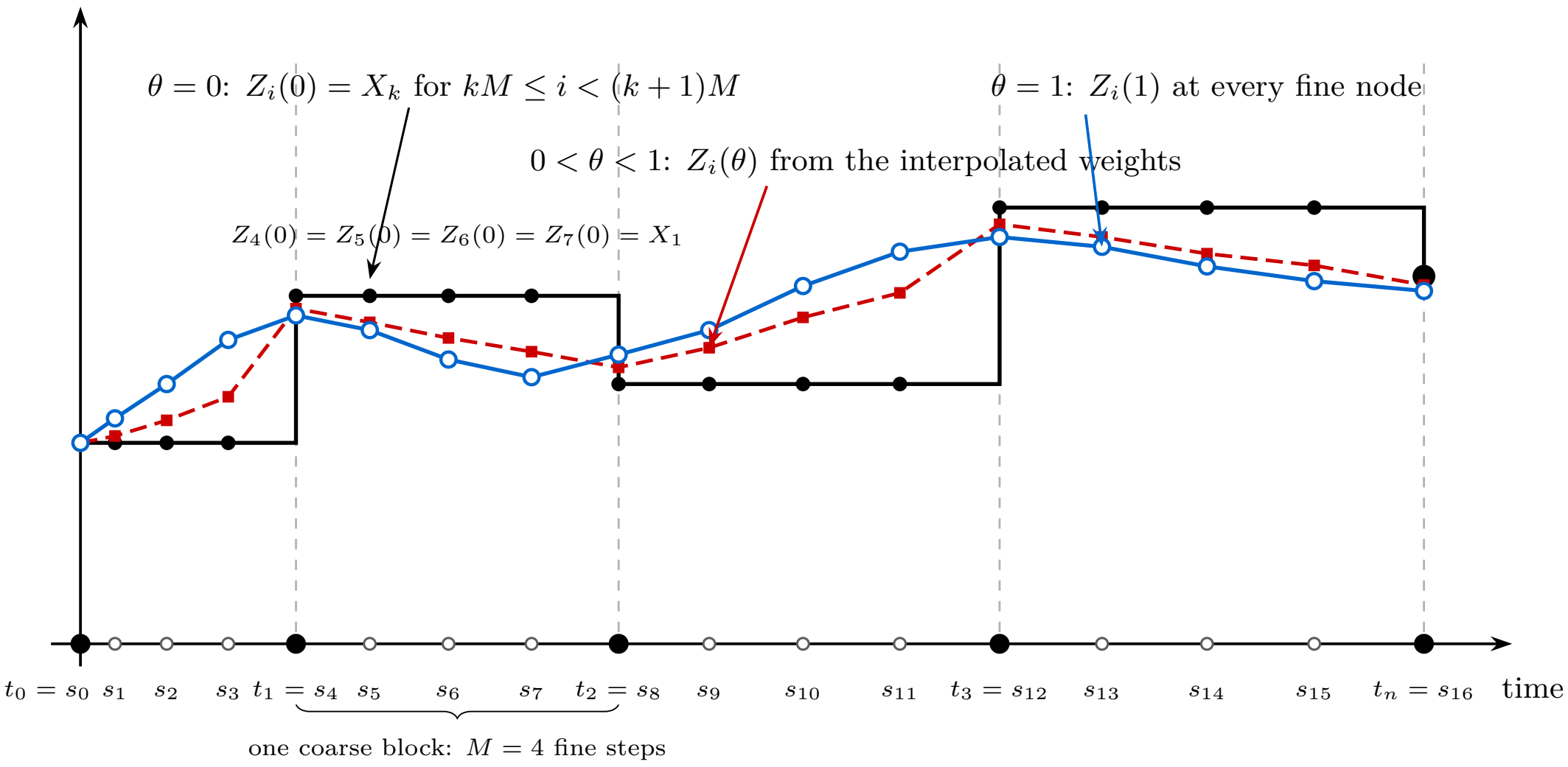
\begin{figure}[t]
\centering
\definecolor{fineblue}{RGB}{0,102,204}
\definecolor{meshgray}{gray}{0.36}
\definecolor{interred}{RGB}{204,0,0}
\resizebox{0.9\linewidth}{!}{%
\begin{tikzpicture}[
  x=1cm,
  y=1cm,
  axis/.style={-{Stealth[length=2.2mm,width=1.5mm]},draw=black,solid,line width=0.8pt},
  coarsepoint/.style={circle,draw=black,fill=black,inner sep=2.2pt},
  finepoint/.style={circle,draw=fineblue,fill=white,line width=0.95pt,inner sep=1.55pt},
  interpoint/.style={rectangle,draw=interred,fill=interred,line width=0.85pt,inner sep=1.25pt},
  meshfine/.style={circle,draw=meshgray,fill=white,line width=0.65pt,inner sep=1.2pt},
  meshcoarse/.style={circle,draw=black,fill=black,inner sep=1.9pt}
]

\foreach \i in {0,...,16}{
  \pgfmathsetmacro{\xx}{0.90+13.70*pow(\i/16,1.32)}
  \coordinate (s\i) at (\xx,1.15);
}

\draw[axis] (0.60,1.15) -- (15.50,1.15)
  node[below=6pt,xshift=6pt,font=\fontsize{9}{11}\selectfont] {time};
\draw[axis] (0.90,0.92) -- (0.90,7.65);

\foreach \i in {4,8,12,16}{
  \draw[gray!60,dashed,line width=0.6pt]
    ($(s\i)+(0,0.12)$) -- ($(s\i)+(0,5.95)$);
}

\foreach \i in {0,...,16}{
  \pgfmathtruncatemacro{\rem}{mod(\i,4)}
  \ifnum\rem=0
    \node[meshcoarse] at (s\i) {};
  \else
    \node[meshfine] at (s\i) {};
  \fi
}

\node[below=7pt,xshift=-9.5pt,font=\fontsize{7}{8}\selectfont] at (s0) {$t_0=s_0$};
\foreach \i in {1,2,3,5,6,7,9,10,11,13,14,15}{
  \node[below=7pt,font=\fontsize{7}{8}\selectfont] at (s\i) {$\vphantom{t}s_{\i}$};
}
\node[below=7pt,font=\fontsize{7}{8}\selectfont] at (s4) {$t_1=s_4$};
\node[below=7pt,font=\fontsize{7}{8}\selectfont] at (s8) {$t_2=s_8$};
\node[below=7pt,font=\fontsize{7}{8}\selectfont] at (s12) {$t_3=s_{12}$};
\node[below=7pt,font=\fontsize{7}{8}\selectfont] at (s16) {$t_n=s_{16}$};

\coordinate (X0) at ($(s0)+(0,2.05)$);
\coordinate (X1) at ($(s4)+(0,3.55)$);
\coordinate (X2) at ($(s8)+(0,2.65)$);
\coordinate (X3) at ($(s12)+(0,4.45)$);
\coordinate (X4) at ($(s16)+(0,3.75)$);

\draw[black,line width=1.15pt]
  (X0) -- ($(s4)+(0,2.05)$) -- (X1)
  -- ($(s8)+(0,3.55)$) -- (X2)
  -- ($(s12)+(0,2.65)$) -- (X3)
  -- ($(s16)+(0,4.45)$) -- (X4);

\foreach \i in {0,1,2,3}{
  \node[coarsepoint,inner sep=1.35pt] at ($(s\i)+(0,2.05)$) {};
}
\foreach \i in {4,5,6,7}{
  \node[coarsepoint,inner sep=1.35pt] at ($(s\i)+(0,3.55)$) {};
}
\foreach \i in {8,9,10,11}{
  \node[coarsepoint,inner sep=1.35pt] at ($(s\i)+(0,2.65)$) {};
}
\foreach \i in {12,13,14,15}{
  \node[coarsepoint,inner sep=1.35pt] at ($(s\i)+(0,4.45)$) {};
}
\node[coarsepoint] at (X4) {};

\coordinate (m0)  at ($(s0)+(0,2.05)$);
\coordinate (m1)  at ($(s1)+(0,2.12)$);
\coordinate (m2)  at ($(s2)+(0,2.28)$);
\coordinate (m3)  at ($(s3)+(0,2.52)$);
\coordinate (m4)  at ($(s4)+(0,3.42)$);
\coordinate (m5)  at ($(s5)+(0,3.28)$);
\coordinate (m6)  at ($(s6)+(0,3.12)$);
\coordinate (m7)  at ($(s7)+(0,2.98)$);
\coordinate (m8)  at ($(s8)+(0,2.82)$);
\coordinate (m9)  at ($(s9)+(0,3.02)$);
\coordinate (m10) at ($(s10)+(0,3.33)$);
\coordinate (m11) at ($(s11)+(0,3.58)$);
\coordinate (m12) at ($(s12)+(0,4.28)$);
\coordinate (m13) at ($(s13)+(0,4.15)$);
\coordinate (m14) at ($(s14)+(0,3.98)$);
\coordinate (m15) at ($(s15)+(0,3.86)$);
\coordinate (m16) at ($(s16)+(0,3.66)$);

\draw[interred,line width=1.05pt,dash pattern=on 5pt off 2.4pt]
  (m0)--(m1)--(m2)--(m3)--(m4)--(m5)--(m6)--(m7)--(m8)
  --(m9)--(m10)--(m11)--(m12)--(m13)--(m14)--(m15)--(m16);
\foreach \i in {0,...,16}{
  \node[interpoint] at (m\i) {};
}

\coordinate (z0)  at ($(s0)+(0,2.05)$);
\coordinate (z1)  at ($(s1)+(0,2.30)$);
\coordinate (z2)  at ($(s2)+(0,2.65)$);
\coordinate (z3)  at ($(s3)+(0,3.10)$);
\coordinate (z4)  at ($(s4)+(0,3.35)$);
\coordinate (z5)  at ($(s5)+(0,3.20)$);
\coordinate (z6)  at ($(s6)+(0,2.90)$);
\coordinate (z7)  at ($(s7)+(0,2.72)$);
\coordinate (z8)  at ($(s8)+(0,2.95)$);
\coordinate (z9)  at ($(s9)+(0,3.20)$);
\coordinate (z10) at ($(s10)+(0,3.65)$);
\coordinate (z11) at ($(s11)+(0,4.00)$);
\coordinate (z12) at ($(s12)+(0,4.15)$);
\coordinate (z13) at ($(s13)+(0,4.05)$);
\coordinate (z14) at ($(s14)+(0,3.85)$);
\coordinate (z15) at ($(s15)+(0,3.70)$);
\coordinate (z16) at ($(s16)+(0,3.60)$);

\draw[fineblue,line width=1.15pt]
  (z0)--(z1)--(z2)--(z3)--(z4)--(z5)--(z6)--(z7)--(z8)
  --(z9)--(z10)--(z11)--(z12)--(z13)--(z14)--(z15)--(z16);
\foreach \i in {0,...,16}{
  \node[finepoint] at (z\i) {};
}

\draw[-{Stealth[length=2mm]},black,line width=0.65pt]
  (4.25,6.62) -- ($(s5)+(0,3.72)$);
\node[anchor=west,font=\fontsize{9}{11}\selectfont,align=left] at (1.45,6.82)
  {$\theta=0$: $Z_i(0)=X_k$ for $kM\le i<(k+1)M$};

\draw[-{Stealth[length=2mm]},interred,line width=0.8pt]
  (7.90,5.82) -- (m9);
\node[anchor=west,font=\fontsize{9}{11}\selectfont] at (5.35,6.06)
  {$0<\theta<1$: $Z_i(\theta)$ from the interpolated weights};

\draw[-{Stealth[length=2mm]},fineblue,line width=0.8pt]
  (11.15,6.55) -- (z13);
\node[anchor=west,font=\fontsize{9}{11}\selectfont] at (10.05,6.82)
  {$\theta=1$: $Z_i(1)$ at every fine node};

\node[font=\fontsize{7}{8}\selectfont,align=center] at
  ($0.5*(s4)+0.5*(s8)+(0,4.16)$)
  {$Z_4(0)=Z_5(0)=Z_6(0)=Z_7(0)=X_1$};

\draw[decorate,decoration={brace,mirror,amplitude=4pt},black]
  ($(s4)+(0,-0.62)$) -- ($(s8)+(0,-0.62)$)
  node[midway,below=6pt,font=\fontsize{7}{8}\selectfont]
  {one coarse block: $M=4$ fine steps};

\end{tikzpicture}%
}
\caption{Schematic illustration of a nested graded mesh and the states $Z_i(\theta)$ for $\theta=0$, $0<\theta<1$, and $\theta=1$ on a common fine index set with $M=4$.}
\label{fig:nested-graded-mesh}
\end{figure}

At $\theta=1$, \eqref{eq:sys} is the Euler scheme on the fine mesh \eqref{eq:fine_mesh}. At $\theta=0$, $Z_i(0)$ is constant on each block $kM\le i<(k+1)M$ (see Figure~\ref{fig:nested-graded-mesh} for illustrations). For $0\le\ell<k\le n$,
\begin{equation*}
 \sum_{j=\ell M}^{(\ell+1)M-1} A_{kM,j}(0)
 = \int_{t_\ell}^{t_{\ell+1}} (t_k - u)^{-\alpha} \dd u, 
 \sum_{j=\ell M}^{(\ell+1)M-1} \sqrt{\delta_j} B_{kM,j}(0) \xi_j
 = (t_k - t_\ell)^{-\beta} \Delta W_\ell.
\end{equation*}
Thus $Z_{kM}(0)=X_k$ pathwise by induction.
By the mean value theorem, the polynomial growth of $D\varphi$, and H\"older's inequality,
\begin{equation*}
 \big|\E[\varphi(x(t_n))-\varphi(Z_{nM}(1))]\big|
 \le C\big(1+\|x(t_n)\|_{2q_0}^{q_0}+\|Z_{nM}(1)\|_{2q_0}^{q_0}\big)\|x(t_n)-Z_{nM}(1)\|_2.
\end{equation*}
If the factor in parentheses is bounded uniformly in $M$ (which will be proven in \eqref{eq:Z_mom} with $p=2q_0$) and, for fixed $N$ and $n$, $\|x(t_n)-Z_{nM}(1)\|_2\to 0$ as $M\to\infty$ (which follows from \eqref{eq:Z_strong} below with $\delta_{nM-1}\le rT/(NM)$), then $\E[\varphi(Z_{nM}(1))]\to\E[\varphi(x(t_n))]$.
Using $Z_{nM}(0)=X_n$ and the continuous differentiability of $\theta\mapsto\E[\varphi(Z_{nM}(\theta))]$ in \eqref{eq:diff_exp} below, we obtain by the fundamental theorem of calculus
\begin{align}
 \E[\varphi(x(t_n))-\varphi(X_n)]
 &=\lim_{M\to\infty}\E[\varphi(Z_{nM}(1))-\varphi(Z_{nM}(0))] \notag\\*
 &=\lim_{M\to\infty}\int_0^1\frac{\dd}{\dd\theta}\E[\varphi(Z_{nM}(\theta))]\dd\theta. \label{eq:weak_limit}
\end{align}
We seek a bound on the integrand uniform in $M$ and $\theta$.

\subsection{Variational equation and Gaussian integration by parts}\label{subsec:sens}

For fixed $N$ and $M$, induction on $i$ in \eqref{eq:sys} shows that $Z_i(\theta)$ and its first and second derivatives in $(\theta,\bm{\xi})$ grow at most polynomially in $|\bm{\xi}|$, uniformly in $\theta\in[0,1]$. Since $D\varphi$ has polynomial growth, the dominated convergence theorem implies that $\theta\mapsto\E[\varphi(Z_{nM}(\theta))]$ is continuously differentiable, with
\begin{equation}\label{eq:diff_exp}
 \frac{\dd}{\dd\theta} \E[\varphi(Z_{nM}(\theta))] = \E\big[ D\varphi(Z_{nM}(\theta)) \partial_\theta Z_{nM}(\theta) \big].
\end{equation}
To express $\partial_\theta Z_{nM}(\theta)$, define the linearized transition matrices for $0\le k<\ell\le nM$ by
\begin{equation}\label{eq:Lambda}
 \Lambda_k^\ell(\theta) := A_{\ell k}(\theta) Df(Z_k(\theta))
 + \sqrt{\delta_k} B_{\ell k}(\theta) \sum_{\nu=1}^m \xi_{k,\nu} Dg_\nu(Z_k(\theta)).
\end{equation}
Differentiating \eqref{eq:sys} with respect to $\theta$ yields $\partial_\theta Z_0(\theta) = 0$ and, for $1 \le i \le nM$,
 \begin{equation}\label{eq:dthetaZ}
 \partial_\theta Z_i(\theta)
 = \sum_{j=0}^{i-1} \dot{A}_{ij} f(Z_j(\theta))
 + \sum_{j=0}^{i-1} \sqrt{\delta_j} \dot{B}_{ij} g(Z_j(\theta)) \xi_j
 + \sum_{k=0}^{i-1} \Lambda_k^i(\theta) \partial_\theta Z_k(\theta).
 \end{equation}

We next record the Gaussian integration-by-parts identity used to treat the stochastic terms in \eqref{eq:dthetaZ}. For $C^1$ functions $Y: \R^{m\times nM} \to \R^d$ and $V: \R^{m\times nM} \to \R^{d\times m}$, we define the Jacobian and row-wise divergence with respect to $\xi_j$ by
\begin{equation*}
 (\nabla_{\xi_j} Y)_{a\nu} := \partial_{\xi_{j,\nu}} Y_a, \quad
 (\operatorname{div}_{\xi_j} V)_a := \sum_{\nu=1}^m \partial_{\xi_{j,\nu}} V_{a\nu},
 \quad 1 \le a \le d,\; 1 \le \nu \le m.
\end{equation*}
For $\theta \in [0,1]$ and $0 \le i \le nM$, we set $\nabla_{\bm{\xi}} Z_i(\theta) := \{\nabla_{\xi_j} Z_i(\theta)\}_{j=0}^{nM-1}$, the blocks of which vanish for $j \ge i$ by the $\mathcal{G}_i$-measurability of $Z_i(\theta)$.

Let $\bm{K} = \{K_j\}_{j=0}^{nM-1}$ be a sequence of $\R^{d\times m}$-valued $C^1$ random matrices whose entries and first $\bm{\xi}$-derivatives grow at most polynomially in $|\bm{\xi}|$. Any sequence $\{K_j\}_{j=0}^{i-1}$ with $i < nM$ is extended to length $nM$ by setting $K_j := 0$ for $j \ge i$. Viewing $\nabla_{\bm{\xi}} Z_i(\theta)$ and $\bm{K}$ as $d \times (mnM)$ block matrices, we define
\begin{equation*}
 \bm{K} \cdot \bm{\xi} := \!\sum_{j=0}^{nM-1} K_j \xi_j, \,
 \operatorname{div}_{\bm{\xi}} \bm{K} := \!\sum_{j=0}^{nM-1} \operatorname{div}_{\xi_j} K_j, \,
 \big(\nabla_{\bm{\xi}} Z_i(\theta)\big) \bm{K}^\top := \!\sum_{j=0}^{nM-1} \big(\nabla_{\xi_j} Z_i(\theta)\big) K_j^\top.
\end{equation*}
Applying finite-dimensional Gaussian integration by parts $\E[\psi(\bm{\xi})\cdot\xi_j] = \E[\operatorname{div}_{\xi_j}\psi(\bm{\xi})]$ \cite[Lemma~1.2.2 and (1.31)]{Nualart} to each summand $D\varphi(Z_{nM}(\theta)) K_j \xi_j$ and using the symmetry of $D^2\varphi(Z_{nM}(\theta))$ yields
\begin{equation}\label{eq:ibp}
 \E\big[D\varphi(Z_{nM}(\theta)) (\bm{K} \cdot \bm{\xi})\big]
 = \E\Big[ D^2\varphi(Z_{nM}(\theta)) : \big(\nabla_{\bm{\xi}} Z_{nM}(\theta)\big) \bm{K}^\top
 + D\varphi(Z_{nM}(\theta)) \operatorname{div}_{\bm{\xi}} \bm{K} \Big].
\end{equation}

\subsection{Decomposition of the interpolation derivative}\label{subsec:decomp}

To apply \eqref{eq:ibp} to \eqref{eq:diff_exp}, we aim to write the interpolation derivative in \eqref{eq:dthetaZ} as
\begin{equation}\label{eq:split_form}
 \partial_\theta Z_i(\theta) = P_i(\theta) + \bm{Q}_i(\theta) \cdot \bm{\xi},
\end{equation}
with a drift remainder $P_i(\theta)$ and a sum $\bm{Q}_i(\theta) \cdot \bm{\xi}$ of Gaussian increments with random coefficients. The second sum in \eqref{eq:dthetaZ} is already of this form. In the first sum, bounding $|\dot{A}_{ij}|$ directly would yield only $\mathcal{O}(N^{-(1-\alpha)})$ at $t_N = T$, which is insufficient for $\alpha > 2\beta$. Instead, we write
\begin{equation*}
 \sum_{j=0}^{i-1} \dot{A}_{ij} f(Z_j(\theta))
 = \Big(\sum_{j=0}^{i-1} \dot{A}_{ij}\Big) f(Z_i(\theta))
 - \sum_{j=0}^{i-1} \dot{A}_{ij}\big[f(Z_i(\theta)) - f(Z_j(\theta))\big].
\end{equation*}
At $i = nM$, we have $\widehat{s}_{nM} = s_{nM} = t_n$ and $\sum_{j=0}^{nM-1} A_{nM,j}(1) = \sum_{j=0}^{nM-1} A_{nM,j}(0) = \int_0^{t_n} (t_n - u)^{-\alpha} \dd u$, so that
\begin{equation}\label{eq:coarse_cancel}
 \sum_{j=0}^{nM-1} \dot{A}_{nM,j} = 0,
\end{equation}
and the first term on the right-hand side vanishes.
In the second term, the diffusion part of $Z_i(\theta) - Z_j(\theta)$ satisfies
\begin{equation*}
 \left\|\sum_{k=0}^{i-1} \sqrt{\delta_k}\big[B_{ik}(\theta)-B_{jk}(\theta)\big] g(Z_k(\theta))\xi_k\right\|_p
 \le C_p (s_i-s_j+h_n)^{1/2-\beta}, \quad 0 \le j < i \le nM.
\end{equation*}
This follows from the Burkholder--Davis--Gundy inequality and \eqref{eq:Z_mom}, \eqref{eq:rows}, \eqref{eq:row_diff_pt} below.
When $\alpha \le 1/2 + \beta$, a direct $L^p(\Omega)$ bound on $Z_i(\theta) - Z_j(\theta)$ suffices for proving \eqref{eq:gpoint} without further decomposition; when $\alpha > 1/2 + \beta$, however, it gives at most $\mathcal{O}(N^{-(3/2 - \alpha - \beta)})$ at $t_N = T$, which falls short of $\mathcal{O}(N^{-(1-2\beta)})$. To treat the full range $(\alpha,\beta) \in (0,1) \times (0,1/2)$ uniformly, we iteratively peel off terms involving the Gaussian increments, splitting $Z_i(\theta) - Z_j(\theta)$ into a smoother drift remainder $R_{ij}(\theta)$ and a term $\bm{K}_{ij}(\theta) \cdot \bm{\xi}$.

Fix $\theta \in [0,1]$, an integer $J > (1 - \alpha)^{-1}$, and $1 \le i \le nM$. For $0 \le j < i$, we initialize the iteration by setting
\begin{align}
 R_{ij}^{(0)}(\theta) &:= \sum_{k=0}^{i-1} \big[A_{ik}(\theta) - A_{jk}(\theta)\big] f(Z_k(\theta)), \label{eq:inc_init}\\*
 \bm{K}_{ij}^{(0)}(\theta) &:= \Big\{\sqrt{\delta_k}\big[B_{ik}(\theta) - B_{jk}(\theta)\big] g(Z_k(\theta))\Big\}_{k=0}^{i-1}, \notag
\end{align}
so that $Z_i(\theta) - Z_j(\theta) = R_{ij}^{(0)}(\theta) + \bm{K}_{ij}^{(0)}(\theta) \cdot \bm{\xi}$ by \eqref{eq:sys} (since $A_{jk}(\theta) = B_{jk}(\theta) = 0$ for $k \ge j$). For $z, z' \in \R^d$, define the secant matrix
\begin{equation}\label{eq:secant}
 F(z, z') := \int_0^1 Df\big(z' + u(z - z')\big) \dd u \in \R^{d\times d},
\end{equation}
so that $f(z) - f(z') = F(z, z')(z - z')$, and set $F(z, z') \bm{K} := \{F(z, z') K_j\}_{j=0}^{nM-1}$ for a sequence $\bm{K} = \{K_j\}_{j=0}^{nM-1}$. For $\eta = 0, 1/J, \dots, 1 - 1/J$ and $\eta' := \eta + 1/J$, we define recursively
\begin{align}
 R_{ij}^{(\eta')}(\theta)
 &:= \Big(\sum_{k=0}^{i-1} \big[A_{ik}(\theta) - A_{jk}(\theta)\big]\Big) f(Z_i(\theta)) \label{eq:update}\\*
 &\quad - \sum_{k=0}^{i-1} \big[A_{ik}(\theta) - A_{jk}(\theta)\big] F(Z_k(\theta), Z_i(\theta)) R_{ik}^{(\eta)}(\theta), \notag\\*
 \bm{K}_{ij}^{(\eta')}(\theta)
 &:= \bm{K}_{ij}^{(0)}(\theta)
 - \sum_{k=0}^{i-1} \big[A_{ik}(\theta) - A_{jk}(\theta)\big] F(Z_k(\theta), Z_i(\theta)) \bm{K}_{ik}^{(\eta)}(\theta). \notag
\end{align}
At each step, we collect the terms involving explicit Gaussian 
increments in $\bm K_{ij}^{(\eta')}(\theta)\cdot{\bm{\xi}}$.
Since $1/J<1-\alpha$, the exponent of $s_i-s_j+h_n$ in the 
$L^4$-bound for the remainder increases by $1/J$ at each step, 
from $0$ to $1$ after $J$ steps (see \eqref{eq:R_levels}). Set
\begin{equation*}
 (R_{ij}(\theta), \bm{K}_{ij}(\theta)) := (R_{ij}^{(1)}(\theta), \bm{K}_{ij}^{(1)}(\theta)).
\end{equation*}

\begin{lemma}\label{lem:inc_alg}
Under Assumption~\ref{ass:main}, for every $\theta \in [0,1]$ and $0 \le j < i \le nM$, $R_{ij}(\theta)$ and $\bm{K}_{ij}(\theta) = \{K_{ij,k}(\theta)\}_{k=0}^{nM-1}$ are $\mathcal{G}_i$-measurable and $C^1$ in $\bm{\xi}$ with polynomial growth, $K_{ij,k}(\theta) = 0$ for $k \ge i$, and
\begin{equation}\label{eq:inc_def}
 Z_i(\theta) - Z_j(\theta) = R_{ij}(\theta) + \bm{K}_{ij}(\theta) \cdot \bm{\xi}.
\end{equation}
\end{lemma}

The proof proceeds by induction on the levels $\eta=0,1/J,\ldots,1$ in \eqref{eq:update} and is given in Appendix~\ref{app:proofs}.

To construct \eqref{eq:split_form}, set $P_0(\theta)=0$
and $\bm H_0(\theta)=0$.
For $1\le i\le nM$, write
$\bm H_i(\theta)=\{H_{i,j}(\theta)\}_{j=0}^{nM-1}$,
with $H_{i,j}(\theta)=0$ for $j\ge i$.
We define $P_i(\theta)$ and $H_{i,j}(\theta)$, $0\le j<i$,
by
\begin{align}
 P_i(\theta)
 &:= \Big(\sum_{j=0}^{i-1} \dot{A}_{ij}\Big) f(Z_i(\theta))
 - \sum_{j=0}^{i-1} \dot{A}_{ij}
 F(Z_j(\theta), Z_i(\theta)) R_{ij}(\theta)
 \label{eq:R_rec}\\*
 &\quad + \sum_{k=0}^{i-1} A_{ik}(\theta)
 Df(Z_k(\theta)) P_k(\theta), \notag\\*
 H_{i,j}(\theta)
 &:= \sqrt{\delta_j}\, \dot{B}_{ij} g(Z_j(\theta))
 + \sqrt{\delta_j}\, B_{ij}(\theta)
 \big\{Dg_\nu(Z_j(\theta)) P_j(\theta)\big\}_{\nu=1}^m
 \label{eq:H_def}\\*
 &\quad - \sum_{\ell=0}^{i-1} \dot{A}_{i\ell}
 F(Z_\ell(\theta), Z_i(\theta))
 K_{i\ell,j}(\theta), \notag
\end{align}
where the matrix
$\big\{Dg_\nu(Z_j(\theta))P_j(\theta)\big\}_{\nu=1}^m$
has columns $Dg_\nu(Z_j(\theta))P_j(\theta)$, and
$K_{i\ell,j}(\theta)$ denotes the $j$-th block of
$\bm K_{i\ell}(\theta)$. Set $Q_{i,j}(\theta)=0$ for $j\ge i$ and, for $0\le j<i\le nM$,
\begin{equation}\label{eq:Q_rec}
 Q_{i,j}(\theta) := H_{i,j}(\theta) + \sum_{k=j+1}^{i-1} \Lambda_k^i(\theta) Q_{k,j}(\theta).
\end{equation}
Note that in \eqref{eq:R_rec}, $P_i(\theta)$ is propagated only through the drift part $A_{ik}(\theta) Df(Z_k(\theta))$ of $\Lambda_k^i(\theta)$, whereas the stochastic part enters $\bm{H}_i(\theta)$ in \eqref{eq:H_def}.

\begin{lemma}\label{lem:decomp}
Under Assumption~\ref{ass:main}, for every $\theta \in [0,1]$ and $0 \le i \le nM$, $P_i(\theta)$, $\bm{H}_i(\theta) = \{H_{i,j}(\theta)\}_{j=0}^{nM-1}$, and $\bm{Q}_i(\theta) = \{Q_{i,j}(\theta)\}_{j=0}^{nM-1}$ are $\mathcal{G}_i$-measurable and $C^1$ in $\bm{\xi}$ with polynomial growth, $H_{i,j}(\theta) = Q_{i,j}(\theta) = 0$ for $j \ge i$, and
\begin{equation}\label{eq:split}
 \partial_\theta Z_i(\theta) = P_i(\theta) + \bm{Q}_i(\theta) \cdot \bm{\xi}.
\end{equation}
\end{lemma}

\begin{proof}
By \eqref{eq:H_def}, \eqref{eq:Q_rec}, and Lemma~\ref{lem:inc_alg}, we have $H_{i,j}(\theta) = Q_{i,j}(\theta) = 0$ for $j \ge i$, and the measurability and regularity properties follow by induction on $i$ from \eqref{eq:Lambda} and \eqref{eq:R_rec}--\eqref{eq:Q_rec}, because every factor in these recursions with index less than $i$ is $\mathcal{G}_i$-measurable and $C^1$ in $\bm{\xi}$ with polynomial growth. Note that an individual $Q_{i,j}(\theta)$ need not be $\mathcal{G}_j$-measurable.

Set $Y_i(\theta)=\partial_\theta Z_i(\theta)-P_i(\theta)$. In \eqref{eq:dthetaZ}, substitute
$f(Z_j(\theta))=f(Z_i(\theta))-F(Z_j(\theta),Z_i(\theta))(R_{ij}(\theta)+\bm K_{ij}(\theta)\cdot\bm{\xi})$
from \eqref{eq:inc_def} and subtract \eqref{eq:R_rec}. The stochastic part of $\Lambda_k^i(\theta) P_k(\theta)$ supplies the columns $Dg_\nu(Z_k(\theta))P_k(\theta)$ in \eqref{eq:H_def}, giving
\begin{equation*}
 Y_i(\theta)=\bm H_i(\theta)\cdot\bm{\xi}+\sum_{k=0}^{i-1}\Lambda_k^i(\theta)Y_k(\theta),\qquad Y_0(\theta)=0.
\end{equation*}
Multiplying \eqref{eq:Q_rec} by $\xi_j$ and summing over $j<i$ gives the same recursion for $\bm Q_i(\theta)\cdot\bm{\xi}$. Indeed, $Q_{k,j}(\theta)=0$ for $j\ge k$ implies
\begin{equation*}
 \sum_{j=0}^{i-1}\sum_{k=j+1}^{i-1}\Lambda_k^i(\theta) Q_{k,j}(\theta)\xi_j
 =\sum_{k=0}^{i-1}\Lambda_k^i(\theta)(\bm Q_k(\theta)\cdot\bm{\xi}).
\end{equation*}
The initial values agree, proving \eqref{eq:split}.
\end{proof}

At $i=nM$, Lemma~\ref{lem:decomp} allows us to substitute \eqref{eq:split} in \eqref{eq:diff_exp}. Applying \eqref{eq:ibp} with $\bm K=\bm Q_{nM}(\theta)$ gives
\begin{align}\label{eq:diff_split}
 \frac{\dd}{\dd\theta} \E[\varphi(Z_{nM}(\theta))]
 &= \E\Big[ D\varphi(Z_{nM}(\theta)) P_{nM}(\theta)
 + D\varphi(Z_{nM}(\theta)) \operatorname{div}_{\bm{\xi}} \bm{Q}_{nM}(\theta)\\*
 &\qquad\quad + D^2\varphi(Z_{nM}(\theta)) : \big(\nabla_{\bm{\xi}} Z_{nM}(\theta)\big) \bm{Q}_{nM}(\theta)^\top \Big]. \notag
\end{align}

\subsection{A two-parameter lift of the interpolated scheme}\label{subsec:lift}

To treat the last term in \eqref{eq:diff_split}, observe from \eqref{eq:Q_rec} that for $0 \le i \le nM$ the matrix $(\nabla_{\bm{\xi}} Z_i(\theta)) \bm{Q}_i(\theta)^\top$ satisfies
\begin{equation}\label{eq:cov_raw}
 \big(\nabla_{\bm{\xi}} Z_i(\theta)\big) \bm{Q}_i(\theta)^\top
 = \big(\nabla_{\bm{\xi}} Z_i(\theta)\big) \bm{H}_i(\theta)^\top
 + \sum_{j=0}^{i-1} \big(\nabla_{\xi_j} Z_i(\theta)\big)
 \bigg(\sum_{k=j+1}^{i-1} \Lambda_k^i(\theta) Q_{k,j}(\theta)\bigg)^\top.
\end{equation}

Two obstacles prevent a direct bound on the second term in \eqref{eq:cov_raw}. First, $\Lambda_k^i(\theta)$, defined in \eqref{eq:Lambda}, contains the factor $\sqrt{\delta_k} \xi_k$, so that bounds without martingale cancellations diverge as $M \to \infty$. These cancellations are not directly available, because $\nabla_{\xi_j} Z_i(\theta)$ depends on $\xi_k,\dots,\xi_{i-1}$ and is not $\mathcal{G}_k$-measurable.
Second, increments of $Z_\ell(\theta)$ involve changes in all past kernel weights. To obtain a local one-step recursion, we freeze the observation index $\ell$ and introduce the two-parameter lift $\{Z_i^\ell(\theta)\}$, a discrete counterpart of \cite{VZ}. \mbox{For $0 \le i \le \ell \le nM$, we define}
\begin{equation*}
 Z_i^\ell(\theta) := x_0 + \sum_{k=0}^{i-1} A_{\ell k}(\theta) f(Z_k(\theta))
 + \sum_{k=0}^{i-1} \sqrt{\delta_k} B_{\ell k}(\theta) g(Z_k(\theta)) \xi_k.
\end{equation*}
Then $Z_\ell^\ell(\theta)=Z_\ell(\theta)$. For fixed $\ell$, $Z_i^\ell(\theta)$ is
$\mathcal G_i$-measurable, and its increment with respect
to $i$,
\[
Z_{i+1}^\ell(\theta)-Z_i^\ell(\theta)
= A_{\ell i}(\theta)f(Z_i(\theta))
+\sqrt{\delta_i}B_{\ell i}(\theta)g(Z_i(\theta))\xi_i,
\qquad 0\le i<\ell,
\]
is the sum of a predictable term and a martingale difference.

Differentiation of the defining sum for $Z_i^\ell(\theta)$ with respect to $\xi_j$ shows that $\nabla_{\xi_j} Z_i^\ell(\theta)$ is $\mathcal{G}_i$-measurable and vanishes for $j \ge i$. For $j<\ell$, its first possibly nonzero value is $\nabla_{\xi_j} Z_{j+1}^\ell(\theta) = \sqrt{\delta_j} B_{\ell j}(\theta) g(Z_j(\theta))$. More generally, with $\Lambda_k^\ell(\theta)$ from \eqref{eq:Lambda}, we obtain for $0 \le j < i \le \ell \le nM$,
\begin{equation}\label{eq:gradZ}
 \nabla_{\xi_j} Z_i^\ell(\theta)
 = \sqrt{\delta_j} B_{\ell j}(\theta) g(Z_j(\theta))
 + \sum_{k=j+1}^{i-1} \Lambda_k^\ell(\theta) \nabla_{\xi_j} Z_k(\theta).
\end{equation}

We next apply a similar lift to the factor $\sum_{k=j+1}^{i-1} \Lambda_k^i(\theta) Q_{k,j}(\theta) = Q_{i,j}(\theta) - H_{i,j}(\theta)$ in \eqref{eq:cov_raw} and \eqref{eq:Q_rec}. Replacing the observation index $i$ in $\Lambda_k^i(\theta)$ by a frozen observation index $q \ge i$, we define $\bm{U}_i^q(\theta) = \{U_{i,j}^q(\theta)\}_{j=0}^{nM-1}$ by $U_{i,j}^q(\theta) := 0$ for $j \ge i$ and
\begin{equation*}
 U_{i,j}^q(\theta) := \sum_{k=j+1}^{i-1} \Lambda_k^q(\theta) Q_{k,j}(\theta),
 \qquad 0 \le j < i \le q \le nM.
\end{equation*}
Here we lift only $Q_{i,j}(\theta) - H_{i,j}(\theta)$ rather than $Q_{i,j}(\theta)$ itself: in \eqref{eq:H_def}, $H_{q,j}(\theta)$ involves $Z_q(\theta)$ and is not $\mathcal{G}_i$-measurable for $i < q$, whereas every summand $\Lambda_k^q(\theta) Q_{k,j}(\theta)$ with $k < i$ is $\mathcal{G}_i$-measurable, where $\Lambda_k^q(\theta)$ is given by \eqref{eq:Lambda}. Consequently, $\bm{U}_i^q(\theta)$ is $\mathcal{G}_i$-measurable, vanishes for $i \in \{0,1\}$, and on the diagonal $q = i$ satisfies
\begin{equation}\label{eq:QHU}
 \bm{Q}_i(\theta) = \bm{H}_i(\theta) + \bm{U}_i^i(\theta), \qquad 0 \le i \le nM.
\end{equation}
Moreover, at fixed $q$, we have $U_{k+1,k}^q(\theta) = 0$ and
\begin{equation}\label{eq:U_step}
 U_{k+1,j}^q(\theta) - U_{k,j}^q(\theta) = \Lambda_k^q(\theta) Q_{k,j}(\theta),
 \qquad 0 \le j < k < q.
\end{equation}

For $0 \le i \le \ell \le nM$, we set $\nabla_{\bm{\xi}} Z_i^\ell(\theta) := \{\nabla_{\xi_j} Z_i^\ell(\theta)\}_{j=0}^{nM-1}$. For $0 \le i \le \ell,q \le nM$, we then define the $\mathcal{G}_i$-measurable matrices
\begin{equation}\label{eq:S_def}
 S_i^{\ell,q}(\theta)
 := \big(\nabla_{\bm{\xi}} Z_i^\ell(\theta)\big) \bm{U}_i^q(\theta)^\top
 = \sum_{j=0}^{i-1} \big(\nabla_{\xi_j} Z_i^\ell(\theta)\big) U_{i,j}^q(\theta)^\top,
\end{equation}
which satisfy $S_0^{\ell,q}(\theta) = S_1^{\ell,q}(\theta) = 0$ for $\ell,q\ge1$. To derive a recursion in $i$, let $1 \le k < \min\{\ell,q\}$. Since $U_{k+1,k}^q(\theta) = 0$, the summand with $j = k$ in $S_{k+1}^{\ell,q}(\theta)$ vanishes, and \eqref{eq:S_def} yields
\begin{align}\label{eq:S_step}
 & S_{k+1}^{\ell,q}(\theta) - S_k^{\ell,q}(\theta)
= \sum_{j=0}^{k-1} \Big[\big(\nabla_{\xi_j} Z_{k+1}^\ell(\theta)\big) U_{k+1,j}^q(\theta)^\top
 - \big(\nabla_{\xi_j} Z_k^\ell(\theta)\big) U_{k,j}^q(\theta)^\top\Big]\\*
 &= \Lambda_k^\ell(\theta) S_k^{k,q}(\theta)
 + \big(\nabla_{\bm{\xi}} Z_k^\ell(\theta)\big) \bm{Q}_k(\theta)^\top \Lambda_k^q(\theta)^\top + \Lambda_k^\ell(\theta) \big(\nabla_{\bm{\xi}} Z_k(\theta)\big) \bm{Q}_k(\theta)^\top \Lambda_k^q(\theta)^\top. \notag
\end{align}
To obtain the second equality, we substitute
\eqref{eq:gradZ} at $i=k+1$ and $i=k$, together with
\eqref{eq:U_step}, into the first line of \eqref{eq:S_step}
and expand the product.
We then use $Z_k(\theta)=Z_k^k(\theta)$ and
$Q_{k,j}(\theta)=0$ for $j\ge k$ to collect the resulting terms.
Since both sides vanish at $k=0$, \eqref{eq:S_step} also holds
in this case.

To eliminate $\bm{Q}_k(\theta)$ from \eqref{eq:S_step}, we set $q = i$ in \eqref{eq:S_def} and use \eqref{eq:QHU}, which gives
\begin{equation}\label{eq:C_decomp}
 \big(\nabla_{\bm{\xi}} Z_i^\ell(\theta)\big) \bm{Q}_i(\theta)^\top
 = \big(\nabla_{\bm{\xi}} Z_i^\ell(\theta)\big) \bm{H}_i(\theta)^\top + S_i^{\ell,i}(\theta),
 \qquad 0 \le i \le \ell \le nM.
\end{equation}
For $\ell = i$, \eqref{eq:C_decomp} reduces to \eqref{eq:cov_raw}. Substituting \eqref{eq:C_decomp} into \eqref{eq:S_step}, summing over $1 \le k \le i - 1$, and using $S_1^{\ell,q}(\theta) = 0$ yields, for $1 \le i \le \ell,q \le nM$,
\begin{align}\label{eq:S_closed}
 S_i^{\ell,q}(\theta)
 &= \sum_{k=1}^{i-1} \Big[\Lambda_k^\ell(\theta) S_k^{k,q}(\theta)
 + \Big(S_k^{\ell,k}(\theta) + \big(\nabla_{\bm{\xi}} Z_k^\ell(\theta)\big) \bm{H}_k(\theta)^\top\Big) \Lambda_k^q(\theta)^\top\\*
 &\qquad\quad + \Lambda_k^\ell(\theta) \Big(S_k^{k,k}(\theta) + \big(\nabla_{\bm{\xi}} Z_k^k(\theta)\big) \bm{H}_k(\theta)^\top\Big) \Lambda_k^q(\theta)^\top\Big]. \notag
\end{align}
Thus \eqref{eq:S_closed} forms a closed Volterra recursion for $\{S_i^{\ell,q}(\theta)\}_{0 \le i \le \ell,q \le nM}$. In each $k$-summand, only $\Lambda_k^\ell(\theta)$ and $\Lambda_k^q(\theta)$ depend on $\xi_k$ while all other factors are $\mathcal{G}_k$-measurable, so \eqref{eq:S_closed} can be estimated via a Doob decomposition once $(\nabla_{\bm{\xi}} Z_i^\ell(\theta)) \bm{H}_i(\theta)^\top$ is controlled uniformly over $0 \le i \le \ell \le nM$.
Finally, substituting \eqref{eq:C_decomp} at $i = \ell = nM$ into \eqref{eq:diff_split} yields the weak error decomposition
\begin{align}
 &\frac{\dd}{\dd\theta} \E[\varphi(Z_{nM}(\theta))]
 = \E\Big[ D\varphi(Z_{nM}(\theta)) P_{nM}(\theta)
 + D\varphi(Z_{nM}(\theta)) \operatorname{div}_{\bm{\xi}} \bm{Q}_{nM}(\theta) \label{eq:diff_lifted}\\*
 &\hspace{7em}{}+ D^2\varphi(Z_{nM}(\theta)) : \Big(\big(\nabla_{\bm{\xi}} Z_{nM}(\theta)\big) \bm{H}_{nM}(\theta)^\top + S_{nM}^{nM,nM}(\theta)\Big) \Big]. \notag
\end{align}

\section{\texorpdfstring{Proof of Theorem~\ref{thm:main}}{Proof of Theorem 2.1}}\label{sec:proofs}

Since $D\varphi$ and $D^2\varphi$ grow at most polynomially by Assumption~\ref{ass:main}, H\"older's inequality applied to \eqref{eq:diff_lifted} yields
\begin{align}
 \Big|\frac{\dd}{\dd\theta} \E[\varphi(Z_{nM}(\theta))]\Big|
 &\le C\Big(\|P_{nM}(\theta)\|_4 + \big\|\operatorname{div}_{\bm{\xi}} \bm{Q}_{nM}(\theta)\big\|_2 \label{eq:dbound}\\*
 &\qquad\quad + \big\|\big(\nabla_{\bm{\xi}} Z_{nM}(\theta)\big) \bm{H}_{nM}(\theta)^\top\big\|_2
 + \|S_{nM}^{nM,nM}(\theta)\|_2\Big), \notag
\end{align}
where $C$ depends only on the constants in Assumption~\ref{ass:main} and on $\|Z_{nM}(\theta)\|_{2q_0}$.

We first establish moment bounds for $Z_i(\theta)$ and $\nabla_{\xi_j} Z_i^\ell(\theta)$. For the drift remainder, we bound $\|P_{nM}(\theta)\|_4$ in Section~\ref{subsec:drift_rem}. Section~\ref{subsec:prop} treats the last three terms in \eqref{eq:dbound} using the recursion \eqref{eq:S_step}. All bounds hold uniformly for $1\le n\le N$, $M\ge1$ and $\theta\in[0,1]$.

\subsection{Discrete Volterra inequalities and moment bounds}\label{subsec:det}

We start the discrete Volterra estimates at an arbitrary node $s_j$, as required in Lemma~\ref{lem:P}.

\begin{lemma}\label{lem:mesh}
Let $0<\gamma<1$, $\sigma>-1$, and $0\le j<nM$.\keepwithlist
\begin{enumerate}
 \item[\textup{(i)}] For $j<i\le nM$,
 \begin{equation*}
 \sum_{k=j+1}^{i-1}\delta_k(s_i-s_k)^{\gamma-1}(s_k-s_j)^\sigma
 \le C(s_i-s_j)^{\gamma+\sigma}.
 \end{equation*}
 \item[\textup{(ii)}] If $b\ge0$, $C_0>0$, and $z_{j+1},\dots,z_{nM}\ge0$ satisfy
 \begin{equation}\label{eq:gr_hyp}
 z_i\le b(s_i-s_j)^\sigma+C_0\sum_{k=j+1}^{i-1}\delta_k(s_i-s_k)^{\gamma-1}z_k,
 \qquad j<i\le nM,
 \end{equation}
 then $z_i\le Cb(s_i-s_j)^\sigma$ for $j<i\le nM$.
\end{enumerate}
The constant $C$ depends only on $r,\gamma,\sigma$ in \textup{(i)} and additionally on $T,C_0$ in \textup{(ii)}.
\end{lemma}

Part \textup{(i)} follows from the step ratio bound \eqref{eq:steps} and~\cite[Lemma~2.1]{GT}, and part \textup{(ii)} is a consequence of part \textup{(i)}. The details are given in Appendix~\ref{app:proofs}.

We first bound the interpolated weights $A_{ij}(\theta)$ and $B_{ij}(\theta)$. Concavity of $u \mapsto u^{1-\alpha}$ gives $\int_{z-h}^z w^{-\alpha} \dd w \le h z^{-\alpha}/(1-\alpha)$ for $0 < h \le z$, which yields $A_{ij}(1) \le C \delta_j (s_i - s_j)^{-\alpha}$ and, when $\widehat{s}_j < \widehat{s}_i$, $A_{ij}(0) \le C \delta_j (\widehat{s}_i - \widehat{s}_j)^{-\alpha}$. For $\widehat{s}_j < \widehat{s}_i$, \eqref{eq:steps} gives $s_i - s_j \le 2^r(\widehat{s}_i - \widehat{s}_j)$. Since $A_{ij}(0)=B_{ij}(0)=0$ when $\widehat{s}_j=\widehat{s}_i$, it follows that for $0\le j<i\le nM$
\begin{equation}\label{eq:rows}
 0 \le A_{ij}(\theta) \le C \delta_j (s_i - s_j)^{-\alpha}, \qquad
 0 \le B_{ij}(\theta) \le C (s_i - s_j)^{-\beta}.
\end{equation}
Since $y^{-\alpha}+y^{-2\beta}\le C y^{\gamma_*-1}$ for $0<y\le T$, we have
\begin{equation}\label{eq:merge}
 A_{ij}(\theta)+\delta_j B_{ij}(\theta)^2\le C\delta_j(s_i-s_j)^{\gamma_*-1},
 \qquad \gamma_*:=\min\{1-\alpha,1-2\beta\}.
\end{equation}

\begin{lemma}\label{lem:Z_mom}
Under Assumption~\ref{ass:main}, for $2\le p<\infty$ and $\theta\in[0,1]$,
\begin{align}
 \max_{0\le i\le nM} \|Z_i(\theta)\|_p &\le C_p, \label{eq:Z_mom}\\*
 \max_{0\le i\le nM} \|x(s_i)-Z_i(1)\|_p &\le C_p\delta_{nM-1}^{\min\{1-\alpha,1/2-\beta\}}. \label{eq:Z_strong}
\end{align}
\end{lemma}

The estimate \eqref{eq:Z_mom} follows from the Burkholder--Davis--Gundy (BDG) inequality and Lemma~\ref{lem:mesh}, and \eqref{eq:Z_strong} is obtained in the same way from the H\"older continuity of $x$ in~\cite[Theorem~2.6]{LHH}. The details are given in Appendix~\ref{app:proofs}.

Finally, we establish fourth-moment bounds for the derivatives $\nabla_{\xi_j} Z_i^\ell(\theta)$ in \eqref{eq:gradZ}, which will be used in Section~\ref{subsec:prop}.

\begin{lemma}\label{lem:P}
Under Assumption~\ref{ass:main}, there exists a constant $C > 0$ such that, for all $1 \le n \le N$, $M \ge 1$, and $\theta \in [0,1]$,
\begin{equation}\label{eq:P_bound}
 \|\nabla_{\xi_j} Z_i^\ell(\theta)\|_4 \le C \sqrt{\delta_j} (s_i - s_j)^{-\beta}, \qquad 0 \le j < i \le \ell \le nM.
\end{equation}
\end{lemma}

The proof combines the BDG inequality with Lemma~\ref{lem:mesh} and is given in Appendix~\ref{app:proofs}.

\subsection{Kernel-weight estimates and the drift remainder}\label{subsec:drift_rem}

We first establish pointwise and weighted-sum estimates for the $\theta$-derivatives and differences of the kernel weights, which will be used to bound $P_i(\theta)$ below and $\bm{H}_i(\theta)$ in Section~\ref{subsec:prop}. Since $0 \le s_\ell - \widehat{s}_\ell < h_n$ for all $0 \le \ell \le nM$, we have $0 \le \widehat{s}_i - \widehat{s}_j < s_i - s_j + h_n$ for $0 \le j < i \le nM$, which accounts for the scales $h_n$ and $s_i - s_j + h_n$ below.

\begin{lemma}\label{lem:weights_pt}
Fix $1 \le n \le N$, $M \ge 1$, and $1 \le i \le nM$, and let either\keepwithlist
\begin{enumerate}
 \item[\textup{(i)}] $\Delta A_k := \dot{A}_{ik}$, $\Delta B_k := \dot{B}_{ik}$, $\tau := h_n$, and $s_* := s_i$, or
 \item[\textup{(ii)}] $\Delta A_k := A_{ik}(\theta) - A_{jk}(\theta)$, $\Delta B_k := B_{ik}(\theta) - B_{jk}(\theta)$, $\tau := s_i - s_j + h_n$, and $s_* := s_j$ for any $\theta \in [0,1]$ and $0 \le j < i$.
\end{enumerate}
Then there exists a constant $C > 0$, independent of $n$, $N$, $M$, $i$, $j$, $k$, and $\theta$, such that for $0 \le k < i$ in case~\textup{(i)} and $0 \le k < j$ in case~\textup{(ii)},
\begin{align}\label{eq:row_diff_pt}
 |\Delta A_k| &\le C \delta_k (s_* - s_k)^{-\alpha} \min\!\Big\{1, \frac{\tau}{s_* - s_k}\Big\},\\*
 |\Delta B_k| &\le C (s_* - s_k)^{-\beta} \min\!\Big\{1, \frac{\tau}{s_* - s_k}\Big\}. \notag
\end{align}
\end{lemma}

Using Lemma~\ref{lem:weights_pt}, we deduce the following kernel-weight sum estimates.

\Needspace*{14\baselineskip}
\begin{lemma}\label{lem:weights}
Under the setting of case~\textup{(i)} or~\textup{(ii)} of Lemma~\ref{lem:weights_pt}, there exists a constant $C > 0$, possibly depending on the exponents below but independent of $n$, $N$, $M$, $i$, $i'$, $j$, and $\theta$, such that
{\thickmuskip=3mu\relax
\begin{gather}
 \sum_{k=0}^{i-1} |\Delta A_k| (s_i - s_k + h_n)^\eta
 \le C \tau^{\eta'} s_i^{1 - \alpha + \eta - \eta'},
 \quad 0 \le \eta \le \eta' \le 1,\ \eta' - \eta < 1 - \alpha, \label{eq:dw}\\*
 \Big|\sum_{k=0}^{i-1} \Delta A_k\Big|
 \le C \tau^\eta s_i^{1 - \alpha - \eta}, \quad 0 \le \eta \le 1, \label{eq:mass}\\*
 \sum_{k=0}^{\min\{i,i'\}-1} \delta_k |\Delta B_k| (s_{i'} - s_k)^{-\beta}
 \le C \tau^{1 - 2\beta}, \quad 0 \le i' \le nM. \label{eq:bw}
\end{gather}}
\end{lemma}

The estimate \eqref{eq:mass} exploits the cancellation obtained by summing the drift weights before taking absolute values. The proofs of Lemmas~\ref{lem:weights_pt} and~\ref{lem:weights} are given in Appendix~\ref{app:proofs}.

Using Lemma~\ref{lem:weights}, we next bound the drift remainder $P_i(\theta)$ in \eqref{eq:R_rec}.

\begin{lemma}\label{lem:P_rem}
Under Assumption~\ref{ass:main}, there exists a constant $C > 0$ such that, for all $1 \le n \le N$, $M \ge 1$, and $\theta \in [0,1]$,
\begin{equation}\label{eq:R_eta}
 \|P_i(\theta)\|_4 \le C h_n^\eta s_i^{1 - \alpha - \eta},
 \qquad 1 \le i \le nM,\; \eta \in \{0,1\},
\end{equation}
and, for $i = nM$,
\begin{equation}\label{eq:P_nM_bound}
 \|P_{nM}(\theta)\|_4 \le C h_n t_n^{1 - 2\alpha}.
\end{equation}
\end{lemma}

\begin{proof}
Fix $\theta \in [0,1]$. To bound $R_{ij}(\theta) = R_{ij}^{(1)}(\theta)$ appearing in \eqref{eq:R_rec}, we prove by induction on $\eta \in \{0, 1/J, \dots, 1\}$ that $R_{ij}^{(\eta)}(\theta)$ defined in \eqref{eq:inc_init}--\eqref{eq:update} satisfies
\begin{equation}\label{eq:R_levels}
 \|R_{ij}^{(\eta)}(\theta)\|_4 \le C s_i^{1 - \alpha} \min\!\Big\{1, \Big(\frac{s_i - s_j + h_n}{s_i}\Big)^\eta\Big\}, \qquad 0 \le j < i \le nM.
\end{equation}
For $\eta = 0$, \eqref{eq:R_levels} follows from \eqref{eq:inc_init}, \eqref{eq:Z_mom}, the linear growth of $f$, and \eqref{eq:dw} in case~\textup{(ii)} of Lemma~\ref{lem:weights} with $\eta = \eta' = 0$. Suppose that \eqref{eq:R_levels} holds at level $\eta \in \{0, 1/J, \dots, 1 - 1/J\}$, and let $\eta' := \eta + 1/J$, so that $\eta' - \eta < 1 - \alpha$. We apply \eqref{eq:Z_mom}, the boundedness of $Df$ and \eqref{eq:R_levels} to \eqref{eq:update}, and then \eqref{eq:mass} and \eqref{eq:dw} in case~\textup{(ii)} of Lemma~\ref{lem:weights}. This leads to
\begin{align*}
 \|R_{ij}^{(\eta')}(\theta)\|_4
 &\le C \left|\sum_{k=0}^{i-1} \big[A_{ik}(\theta) - A_{jk}(\theta)\big]\right| \\*
 &\quad + C s_i^{1 - \alpha - \eta} \sum_{k=0}^{i-1} \big|A_{ik}(\theta) - A_{jk}(\theta)\big| (s_i - s_k + h_n)^\eta \\*
 &\le C (1 + s_i^{1 - \alpha}) s_i^{1 - \alpha - \eta'} (s_i - s_j + h_n)^{\eta'}.
\end{align*}
The same estimate with $(\eta, \eta')$ replaced by $(0, 0)$ yields $\|R_{ij}^{(\eta')}(\theta)\|_4 \le C (1 + s_i^{1 - \alpha}) s_i^{1 - \alpha}$. Since $s_i \le T$, \eqref{eq:R_levels} holds at level $\eta'$ with a uniform constant. Setting $\eta = 1$ in \eqref{eq:R_levels} yields
\begin{equation}\label{eq:R_bound}
 \|R_{ij}(\theta)\|_4 \le C s_i^{1-\alpha-\eta}(s_i - s_j + h_n)^\eta, \qquad \eta \in \{0, 1\}.
\end{equation}

We now bound $P_i(\theta)$ defined in \eqref{eq:R_rec} and fix $\eta \in \{0, 1\}$. Using \eqref{eq:R_bound}, $|F| \le \|Df\|_\infty$, and \eqref{eq:dw} in case~\textup{(i)} of Lemma~\ref{lem:weights} with $\eta' = \eta$, we obtain
\begin{equation}\label{eq:R_force_bound}
 \left\|\sum_{j=0}^{i-1} \dot{A}_{ij} F(Z_j(\theta), Z_i(\theta)) R_{ij}(\theta)\right\|_4
 \le C s_i^{1-\alpha-\eta} \sum_{j=0}^{i-1} |\dot{A}_{ij}| (s_i - s_j + h_n)^\eta
 \le C' h_n^\eta s_i^{2(1-\alpha) - \eta}.
\end{equation}
Applying Minkowski's inequality to \eqref{eq:R_rec} and using \eqref{eq:mass}, \eqref{eq:Z_mom}, \eqref{eq:R_force_bound}, \eqref{eq:rows}, and $s_i^{1-\alpha} \le T^{1-\alpha}$ gives, for $1 \le i \le nM$,
\begin{align*}
 \|P_i(\theta)\|_4
 &\le \Big|\sum_{j=0}^{i-1} \dot{A}_{ij}\Big| \|f(Z_i(\theta))\|_4
 + C h_n^\eta s_i^{2(1-\alpha) - \eta}
 + C \sum_{k=1}^{i-1} A_{ik}(\theta) \|P_k(\theta)\|_4 \\*
 &\le C h_n^\eta s_i^{1 - \alpha - \eta}
 + C \sum_{k=1}^{i-1} \delta_k (s_i - s_k)^{-\alpha} \|P_k(\theta)\|_4.
\end{align*}
Since $1 - \alpha - \eta > -1$ for both $\eta = 0$ and $\eta = 1$, Lemma~\ref{lem:mesh}\textup{(ii)} with $j = 0$ yields \eqref{eq:R_eta}.

It remains to consider $i = nM$, where $s_{nM} = t_n$. There, \eqref{eq:coarse_cancel} eliminates the first term of \eqref{eq:R_rec}. Applying Minkowski's inequality to \eqref{eq:R_rec}, then \eqref{eq:rows}, \eqref{eq:R_force_bound}, and \eqref{eq:R_eta} with $\eta = 1$, and finally Lemma~\ref{lem:mesh}\textup{(i)} with $j = 0$, we obtain
\begin{align*}
 \|P_{nM}(\theta)\|_4
 &\le \bigg\|\sum_{j=0}^{nM-1}\!\dot{A}_{nM,j} F(Z_j(\theta), Z_{nM}(\theta)) R_{nM,j}(\theta)\bigg\|_4
 + C \sum_{k=1}^{nM-1}\!A_{nM,k}(\theta) \|P_k(\theta)\|_4 \\*
 &\le C h_n t_n^{1 - 2\alpha}
 + C h_n \sum_{k=1}^{nM-1} \delta_k (t_n - s_k)^{-\alpha} s_k^{-\alpha}
 \le C' h_n t_n^{1 - 2\alpha}.
\end{align*}
\end{proof}

\subsection{Estimates for the coefficient sequences}\label{subsec:prop}

In view of \eqref{eq:dbound} and \eqref{eq:C_decomp}, for fixed $\theta \in [0,1]$ and any sequence $\bm{K} = \{K_j\}_{j=0}^{nM-1}$ of $C^1$ random matrices with polynomial growth, we define
\begin{equation}\label{eq:seminorm}
 \tnorm{\bm{K}} := \lVert\operatorname{div}_{\bm{\xi}} \bm{K}\rVert_2
 + \max_{0 \le i \le \ell \le nM} \big\|\big(\nabla_{\bm{\xi}} Z_i^\ell(\theta)\big) \bm{K}^\top\big\|_2.
\end{equation}
The seminorm $\tnorm{\bm{K}}$ does not control $\bm{K} \cdot \bm{\xi}$ itself, and only the blocks $K_j$ with $j < i$ enter the product $(\nabla_{\bm{\xi}} Z_i^\ell(\theta)) \bm{K}^\top$, since $\nabla_{\xi_j} Z_i^\ell(\theta) = 0$ for $j \ge i$. Together with \eqref{eq:seminorm}, the following proposition reduces all three remaining terms in \eqref{eq:dbound}, namely $\|\operatorname{div}_{\bm{\xi}} \bm{Q}_{nM}(\theta)\|_2$, $\|(\nabla_{\bm{\xi}} Z_{nM}(\theta)) \bm{H}_{nM}(\theta)^\top\|_2$, and $\|S_{nM}^{nM,nM}(\theta)\|_2$, to $\max_{0 \le i \le nM} \tnorm{\bm{H}_i(\theta)}$.

\begin{proposition}\label{prop:rem}
Under Assumption~\ref{ass:main}, there exists a constant $C > 0$ such that, for all $1 \le n \le N$, $M \ge 1$, and $\theta \in [0,1]$,
\begin{equation}\label{eq:R_Q_bounds}
 \max_{0 \le i \le \ell,q \le nM} \|S_i^{\ell,q}(\theta)\|_2
 + \max_{0 \le i \le nM} \bigl\lVert\operatorname{div}_{\bm{\xi}} \bm{Q}_i(\theta)\bigr\rVert_2
 \le C \max_{0 \le i \le nM} \tnorm{\bm{H}_i(\theta)},
\end{equation}
where $S_i^{\ell,q}(\theta)$, $\bm{Q}_i(\theta)$, and $\bm{H}_i(\theta)$ are defined in \eqref{eq:S_def}, \eqref{eq:Q_rec}, and \eqref{eq:H_def}, respectively.
\end{proposition}

\begin{proof}
Fix $\theta \in [0,1]$. We first bound the first term in \eqref{eq:R_Q_bounds}. Set
\begin{equation*}
 z_k := \max_{k \le \ell,q \le nM} \|S_k^{\ell,q}(\theta)\|_2^2, \qquad 0 \le k \le nM,
\end{equation*}
and fix $1 \le i \le \ell,q \le nM$. Since $S_1^{\ell,q}(\theta) = 0$, splitting each increment $S_{k+1}^{\ell,q}(\theta) - S_k^{\ell,q}(\theta)$ into its conditional mean given $\mathcal{G}_k$ and a $\{\mathcal{G}_{k+1}\}$-martingale difference leads to the Doob decomposition
\begin{equation}\label{eq:doob}
 S_i^{\ell,q}(\theta)
 = \sum_{k=1}^{i-1} \big(\E[S_{k+1}^{\ell,q}(\theta) \mid \mathcal{G}_k] - S_k^{\ell,q}(\theta)\big)
 + \sum_{k=1}^{i-1} \big(S_{k+1}^{\ell,q}(\theta) - \E[S_{k+1}^{\ell,q}(\theta) \mid \mathcal{G}_k]\big).
\end{equation}
Let $w_k := \delta_k (s_i - s_k)^{\gamma_* - 1}$ for $1 \le k < i$, where $\gamma_*$ is given by \eqref{eq:merge}. Since $s_i - s_k \ge \delta_k$ and $u \mapsto (s_i - u)^{\gamma_* - 1}$ is increasing on $[0, s_i)$, we have
\begin{equation}\label{eq:wk}
 w_k \le (s_i - s_k)^{\gamma_*} \le T^{\gamma_*}, \qquad
 \sum_{k=1}^{i-1} w_k \le \int_0^{s_i} (s_i - u)^{\gamma_* - 1} \dd u \le \frac{T^{\gamma_*}}{\gamma_*}.
\end{equation}
Applying the Cauchy--Schwarz inequality with weights $w_k$ to the first sum in \eqref{eq:doob} and $L^2(\Omega)$-orthogonality to the second sum yields
\begin{align}
 \|S_i^{\ell,q}(\theta)\|_2^2
 &\le 2 \Big(\sum_{k=1}^{i-1} w_k\Big)
 \sum_{k=1}^{i-1} w_k^{-1} \big\|\E[S_{k+1}^{\ell,q}(\theta) \mid \mathcal{G}_k] - S_k^{\ell,q}(\theta)\big\|_2^2 \label{eq:doob_L2}\\*
 &\quad + 2 \sum_{k=1}^{i-1} \big\|S_{k+1}^{\ell,q}(\theta) - \E[S_{k+1}^{\ell,q}(\theta) \mid \mathcal{G}_k]\big\|_2^2. \notag
\end{align}
To estimate the two sums in \eqref{eq:doob_L2}, we split $\Lambda_k^\ell(\theta) = \overline{\Lambda}_k^\ell(\theta) + \widetilde{\Lambda}_k^\ell(\theta)$, where
\begin{equation*}
 \overline{\Lambda}_k^\ell(\theta) := A_{\ell k}(\theta) Df(Z_k(\theta)), \qquad
 \widetilde{\Lambda}_k^\ell(\theta) := \sqrt{\delta_k} B_{\ell k}(\theta) \sum_{\nu=1}^m \xi_{k,\nu} Dg_\nu(Z_k(\theta)),
\end{equation*}
so that $\overline{\Lambda}_k^\ell(\theta)$ is $\mathcal{G}_k$-measurable and $\widetilde{\Lambda}_k^\ell(\theta)$ is centered Gaussian conditionally on $\mathcal{G}_k$. By \eqref{eq:rows}, \eqref{eq:merge}, and $s_\ell - s_k \ge s_i - s_k$, we have
\begin{equation}\label{eq:Lambda_cond}
 |\overline{\Lambda}_k^\ell(\theta)| \le C w_k, \qquad
 \E\big[|\widetilde{\Lambda}_k^\ell(\theta)|^2 \big| \mathcal{G}_k\big] \le C w_k, \qquad
 \E\big[|\widetilde{\Lambda}_k^\ell(\theta)|^4 \big| \mathcal{G}_k\big] \le C w_k^2,
\end{equation}
and the same bounds hold with $\ell$ replaced by $q$. By \eqref{eq:C_decomp} and \eqref{eq:seminorm}, we have
\begin{equation}\label{eq:C_bound}
 \big\|\big(\nabla_{\bm{\xi}} Z_{i'}^{\ell'}(\theta)\big) \bm{Q}_{i'}(\theta)^\top\big\|_2
 \le \|S_{i'}^{\ell',i'}(\theta)\|_2 + \tnorm{\bm{H}_{i'}(\theta)},
 \qquad 0 \le i' \le \ell' \le nM,
\end{equation}
so that the $\mathcal{G}_k$-measurable matrices appearing in \eqref{eq:S_step} satisfy
\begin{equation}\label{eq:S_step_L2}
 \max\big\{\|S_k^{k,q}(\theta)\|_2,
 \|(\nabla_{\bm{\xi}} Z_k^\ell(\theta)) \bm{Q}_k(\theta)^\top\|_2,
 \|(\nabla_{\bm{\xi}} Z_k(\theta)) \bm{Q}_k(\theta)^\top\|_2\big\}
 \le z_k^{1/2} + \tnorm{\bm{H}_k(\theta)}.
\end{equation}
Substituting $\Lambda_k^\ell(\theta) = \overline{\Lambda}_k^\ell(\theta) + \widetilde{\Lambda}_k^\ell(\theta)$ and $\Lambda_k^q(\theta) = \overline{\Lambda}_k^q(\theta) + \widetilde{\Lambda}_k^q(\theta)$ into \eqref{eq:S_step} and using $\E[\widetilde{\Lambda}_k^\ell(\theta) \mid \mathcal{G}_k] = \E[\widetilde{\Lambda}_k^q(\theta) \mid \mathcal{G}_k] = 0$, we obtain
\begin{align*}
 & \E[S_{k+1}^{\ell,q}(\theta) \mid \mathcal{G}_k] - S_k^{\ell,q}(\theta)
= \overline{\Lambda}_k^\ell(\theta) S_k^{k,q}(\theta)
 + \big(\nabla_{\bm{\xi}} Z_k^\ell(\theta)\big) \bm{Q}_k(\theta)^\top \overline{\Lambda}_k^q(\theta)^\top \\*
 &\quad + \overline{\Lambda}_k^\ell(\theta) \big(\nabla_{\bm{\xi}} Z_k(\theta)\big) \bm{Q}_k(\theta)^\top \overline{\Lambda}_k^q(\theta)^\top + \E\Big[\widetilde{\Lambda}_k^\ell(\theta) \big(\nabla_{\bm{\xi}} Z_k(\theta)\big) \bm{Q}_k(\theta)^\top \widetilde{\Lambda}_k^q(\theta)^\top \Big| \mathcal{G}_k\Big], \\
 & S_{k+1}^{\ell,q}(\theta) - \E[S_{k+1}^{\ell,q}(\theta) \mid \mathcal{G}_k]
= \widetilde{\Lambda}_k^\ell(\theta) S_k^{k,q}(\theta)
 + \big(\nabla_{\bm{\xi}} Z_k^\ell(\theta)\big) \bm{Q}_k(\theta)^\top \widetilde{\Lambda}_k^q(\theta)^\top \\*
 &\quad + \overline{\Lambda}_k^\ell(\theta) \big(\nabla_{\bm{\xi}} Z_k(\theta)\big) \bm{Q}_k(\theta)^\top \widetilde{\Lambda}_k^q(\theta)^\top + \widetilde{\Lambda}_k^\ell(\theta) \big(\nabla_{\bm{\xi}} Z_k(\theta)\big) \bm{Q}_k(\theta)^\top \overline{\Lambda}_k^q(\theta)^\top \\*
 &\quad + \widetilde{\Lambda}_k^\ell(\theta) \big(\nabla_{\bm{\xi}} Z_k(\theta)\big) \bm{Q}_k(\theta)^\top \widetilde{\Lambda}_k^q(\theta)^\top - \E\Big[\widetilde{\Lambda}_k^\ell(\theta) \big(\nabla_{\bm{\xi}} Z_k(\theta)\big) \bm{Q}_k(\theta)^\top \widetilde{\Lambda}_k^q(\theta)^\top \Big| \mathcal{G}_k\Big].
\end{align*}
Applying \eqref{eq:Lambda_cond} and \eqref{eq:S_step_L2} together with the Cauchy--Schwarz inequality and $w_k \le T^{\gamma_*}$ from \eqref{eq:wk}, we deduce that
\begin{align}
 \big\|\E[S_{k+1}^{\ell,q}(\theta) \mid \mathcal{G}_k] - S_k^{\ell,q}(\theta)\big\|_2
 &\le C w_k \big(z_k^{1/2} + \tnorm{\bm{H}_k(\theta)}\big), \label{eq:S_inc}\\*
 \big\|S_{k+1}^{\ell,q}(\theta) - \E[S_{k+1}^{\ell,q}(\theta) \mid \mathcal{G}_k]\big\|_2^2
 &\le C w_k \big(z_k + \tnorm{\bm{H}_k(\theta)}^2\big). \notag
\end{align}
Substituting \eqref{eq:S_inc} and \eqref{eq:wk} into \eqref{eq:doob_L2} yields
\begin{align*}
 \|S_i^{\ell,q}(\theta)\|_2^2
 &\le C \sum_{k=1}^{i-1} w_k \big(z_k + \tnorm{\bm{H}_k(\theta)}^2\big) \\*
 &\le C \max_{0 \le k \le nM} \tnorm{\bm{H}_k(\theta)}^2
 + C \sum_{k=1}^{i-1} \delta_k (s_i - s_k)^{\gamma_* - 1} z_k.
\end{align*}
Taking the maximum over $\ell, q \in \{i,\dots,nM\}$ gives
\begin{equation*}
 z_i \le C \max_{0 \le k \le nM} \tnorm{\bm{H}_k(\theta)}^2
 + C \sum_{k=1}^{i-1} \delta_k (s_i - s_k)^{\gamma_* - 1} z_k,
 \qquad 1 \le i \le nM.
\end{equation*}
Lemma~\ref{lem:mesh}\textup{(ii)} with $j = 0$ and $\sigma = 0$ yields
\begin{equation}\label{eq:S_norm}
 \max_{0 \le i \le \ell,q \le nM} \|S_i^{\ell,q}(\theta)\|_2
 = \max_{0 \le i \le nM} z_i^{1/2}
 \le C \max_{0 \le k \le nM} \tnorm{\bm{H}_k(\theta)}.
\end{equation}

We now bound the divergence. Applying $\operatorname{div}_{\bm{\xi}}$ to \eqref{eq:Q_rec} and using $\bm{Q}_0(\theta) = 0$ together with $Q_{k,j}(\theta) = 0$ for $j \ge k$, so that $\xi_k$ is not differentiated, we obtain $\operatorname{div}_{\bm{\xi}} \bm{Q}_0(\theta) = 0$ and, for $1 \le i \le nM$,
\begin{align}
 &\operatorname{div}_{\bm{\xi}} \bm{Q}_i(\theta)
 = \operatorname{div}_{\bm{\xi}} \bm{H}_i(\theta) \label{eq:divQ_exp}\\*
 &\qquad + \sum_{k=1}^{i-1} A_{ik}(\theta) \Big[Df(Z_k(\theta)) \operatorname{div}_{\bm{\xi}} \bm{Q}_k(\theta)
 + D^2 f(Z_k(\theta)) : \big(\nabla_{\bm{\xi}} Z_k(\theta)\big) \bm{Q}_k(\theta)^\top\Big] \notag\\*
 &\qquad + \sum_{k=1}^{i-1} \sqrt{\delta_k} B_{ik}(\theta) \sum_{\nu=1}^m \xi_{k,\nu}
 \Big[Dg_\nu(Z_k(\theta)) \operatorname{div}_{\bm{\xi}} \bm{Q}_k(\theta) \notag\\*
 &\hspace{12em}
 + D^2 g_\nu(Z_k(\theta)) : \big(\nabla_{\bm{\xi}} Z_k(\theta)\big) \bm{Q}_k(\theta)^\top\Big]. \notag
\end{align}
Since every bracketed expression in \eqref{eq:divQ_exp} is $\mathcal{G}_k$-measurable, the summands of the stochastic sum are orthogonal in $L^2(\Omega)$ across $k$ and $\nu$. Moreover, \eqref{eq:C_bound} and \eqref{eq:S_norm} give
\begin{equation}\label{eq:first_norm}
 \max_{0 \le i \le nM} \big\|(\nabla_{\bm{\xi}} Z_i(\theta)) \bm{Q}_i(\theta)^\top\big\|_2 \le C \max_{0 \le k \le nM} \tnorm{\bm{H}_k(\theta)}.
\end{equation}
Applying the Cauchy--Schwarz inequality with weights $A_{ik}(\theta)$ to the drift sum in \eqref{eq:divQ_exp} and $L^2(\Omega)$-orthogonality to the stochastic sum, and using the boundedness of $Df, D^2 f, Dg_\nu, D^2 g_\nu$, we obtain
\begin{align*}
 &\lVert\operatorname{div}_{\bm{\xi}} \bm{Q}_i(\theta)\rVert_2^2 \le 3 \lVert\operatorname{div}_{\bm{\xi}} \bm{H}_i(\theta)\rVert_2^2 \\*
 &\qquad + C \sum_{k=1}^{i-1} \big(A_{ik}(\theta) + \delta_k B_{ik}(\theta)^2\big)
 \Big(\lVert\operatorname{div}_{\bm{\xi}} \bm{Q}_k(\theta)\rVert_2^2
 + \big\|(\nabla_{\bm{\xi}} Z_k(\theta)) \bm{Q}_k(\theta)^\top\big\|_2^2\Big) \\*
 &\quad \le C \tnorm{\bm{H}_i(\theta)}^2
 + C \sum_{k=1}^{i-1} \delta_k (s_i - s_k)^{\gamma_* - 1}
 \Big(\lVert\operatorname{div}_{\bm{\xi}} \bm{Q}_k(\theta)\rVert_2^2
 + \max_{0 \le j \le nM} \tnorm{\bm{H}_j(\theta)}^2\Big) \\*
 &\quad \le C \max_{0 \le j \le nM} \tnorm{\bm{H}_j(\theta)}^2
 + C \sum_{k=1}^{i-1} \delta_k (s_i - s_k)^{\gamma_* - 1} \lVert\operatorname{div}_{\bm{\xi}} \bm{Q}_k(\theta)\rVert_2^2,
\end{align*}
where the second inequality uses \eqref{eq:seminorm}, \eqref{eq:rows}, \eqref{eq:merge}, and \eqref{eq:first_norm}, and the last uses $\sum_{k=1}^{i-1} \delta_k (s_i - s_k)^{\gamma_* - 1} \le T^{\gamma_*}/\gamma_*$ from \eqref{eq:wk}.
Lemma~\ref{lem:mesh}\textup{(ii)} with $j = 0$ and $\sigma = 0$ yields
$
 \max_{0 \le i \le nM} \lVert\operatorname{div}_{\bm{\xi}} \bm{Q}_i(\theta)\rVert_2 \le C \max_{0 \le k \le nM} \tnorm{\bm{H}_k(\theta)},
$
which together with \eqref{eq:S_norm} proves \eqref{eq:R_Q_bounds}.
\end{proof}

By Proposition~\ref{prop:rem}, it remains to bound $\max_{0 \le i \le nM} \tnorm{\bm{H}_i(\theta)}$. To this end, we first establish two auxiliary estimates for the seminorm $\tnorm{\cdot}$ defined in \eqref{eq:seminorm}.

\begin{lemma}\label{lem:row_ops}
Under Assumption~\ref{ass:main}, there exists a constant $C > 0$ such that, for all $1 \le n \le N$, $M \ge 1$, and $\theta \in [0,1]$, the following statements hold.
\begin{enumerate}
 \item[\textup{(i)}] For every sequence $\bm{K}$ of $C^1$ random matrices with polynomial growth and all $0 \le i, j \le nM$,
 \begin{equation}\label{eq:product}
 \tnorm{F(Z_i(\theta), Z_j(\theta)) \bm{K}} \le C \tnorm{\bm{K}}.
 \end{equation}
 \item[\textup{(ii)}] Let $1 \le i \le nM$, and let $\Delta B_k$ and $\tau$ be as in case~\textup{(i)} or~\textup{(ii)} of Lemma~\ref{lem:weights_pt}. Then
 \begin{equation}\label{eq:noise}
 \Tnorm{\big\{\sqrt{\delta_k} \Delta B_k g(Z_k(\theta))\big\}_{k=0}^{i-1}} \le C \tau^{1 - 2\beta}.
 \end{equation}
\end{enumerate}
\end{lemma}

Part \textup{(i)} follows from the product and chain rules, and part \textup{(ii)} from H\"older's inequality, \eqref{eq:P_bound}, and \eqref{eq:bw}. The details are given in Appendix~\ref{app:proofs}.

\begin{lemma}\label{lem:H_bound}
Under Assumption~\ref{ass:main}, there exists a constant $C > 0$ such that, for all $1 \le n \le N$, $M \ge 1$, and $\theta \in [0,1]$, the coefficient sequences $\bm{H}_i(\theta)$ in \eqref{eq:H_def} satisfy
\begin{equation}\label{eq:H_bound}
 \max_{0 \le i \le nM} \tnorm{\bm{H}_i(\theta)} \le C h_n^{1 - 2\beta}.
\end{equation}
\end{lemma}

\begin{proof}
Fix $\theta \in [0,1]$. To bound $\bm{K}_{ij}(\theta) = \bm{K}_{ij}^{(1)}(\theta)$ appearing in \eqref{eq:H_def}, we show by induction on $\eta \in \{0, 1/J, \dots, 1\}$ that $\bm{K}_{ij}^{(\eta)}(\theta)$ defined in \eqref{eq:inc_init}--\eqref{eq:update} satisfies
\begin{equation}\label{eq:K_inc}
 \tnorm{\bm{K}_{ij}^{(\eta)}(\theta)} \le C (s_i - s_j + h_n)^{1 - 2\beta}, \qquad 0 \le j < i \le nM.
\end{equation}
For $\eta = 0$, \eqref{eq:K_inc} holds by Lemma~\ref{lem:row_ops}\textup{(ii)} in case~\textup{(ii)} of Lemma~\ref{lem:weights_pt}. Assume that \eqref{eq:K_inc} holds at level $\eta \in \{0, 1/J, \dots, 1 - 1/J\}$, and let $\eta' := \eta + 1/J$. By \eqref{eq:update}, the triangle inequality for the seminorm, \eqref{eq:product} and \eqref{eq:K_inc} at levels $0$ and $\eta$, we have
\begin{align*}
 \tnorm{\bm{K}_{ij}^{(\eta')}(\theta)}
 &\le \tnorm{\bm{K}_{ij}^{(0)}(\theta)}
 + \sum_{k=0}^{i-1} \big|A_{ik}(\theta) - A_{jk}(\theta)\big| \tnorm{F(Z_k(\theta), Z_i(\theta)) \bm{K}_{ik}^{(\eta)}(\theta)} \\*
 &\le C (s_i - s_j + h_n)^{1 - 2\beta}
 + C \sum_{k=0}^{i-1} \big|A_{ik}(\theta) - A_{jk}(\theta)\big| (s_i - s_k + h_n)^{1 - 2\beta} \\*
 &\le C (1 + s_i^{1 - \alpha}) (s_i - s_j + h_n)^{1 - 2\beta}
 \le C (s_i - s_j + h_n)^{1 - 2\beta},
\end{align*}
where the third inequality applies \eqref{eq:dw} in case~\textup{(ii)} of Lemma~\ref{lem:weights} with $\eta = \eta' = 1 - 2\beta$, and the last uses $s_i \le T$. Thus \eqref{eq:K_inc} holds at level $\eta'$, and setting $\eta = 1$ bounds $\tnorm{\bm{K}_{ij}(\theta)}$.

We now estimate $\tnorm{\bm{H}_i(\theta)}$. Since $\bm{H}_0(\theta) = 0$, we fix $1 \le i \le nM$ and treat the three terms on the right-hand side of \eqref{eq:H_def} separately. For the first term, \eqref{eq:noise} in case~\textup{(i)} of Lemma~\ref{lem:weights_pt} gives
\begin{equation}\label{eq:H_term1}
 \Tnorm{\big\{\sqrt{\delta_j} \dot{B}_{ij} g(Z_j(\theta))\big\}_{j=0}^{i-1}} \le C h_n^{1 - 2\beta}.
\end{equation}
For the last term in \eqref{eq:H_def}, using \eqref{eq:product}, \eqref{eq:K_inc} at $\eta = 1$, \eqref{eq:dw} in case~\textup{(i)} of Lemma~\ref{lem:weights} with $\eta = \eta' = 1 - 2\beta$, and $s_i^{1-\alpha} \le T^{1-\alpha}$ yields
\begin{align}
 &\Tnorm{\sum_{j=0}^{i-1} \dot{A}_{ij} F(Z_j(\theta), Z_i(\theta)) \bm{K}_{ij}(\theta)}
 \le \sum_{j=0}^{i-1} |\dot{A}_{ij}| \tnorm{F(Z_j(\theta), Z_i(\theta)) \bm{K}_{ij}(\theta)} \label{eq:H_term3}\\*
 &\quad \le C \sum_{j=0}^{i-1} |\dot{A}_{ij}| \tnorm{\bm{K}_{ij}(\theta)}
 \le C \sum_{j=0}^{i-1} |\dot{A}_{ij}| (s_i - s_j + h_n)^{1 - 2\beta} \notag\\*
 &\quad \le C h_n^{1 - 2\beta} s_i^{1 - \alpha}
 \le C' h_n^{1 - 2\beta}. \notag
\end{align}

It remains to estimate the term
$
 \bm{V}_i(\theta) := \big\{\sqrt{\delta_j} B_{ij}(\theta) \{Dg_\nu(Z_j(\theta)) P_j(\theta)\}_{\nu=1}^m\big\}_{j=0}^{i-1}.
$
By \eqref{eq:R_eta} with $\eta = 0$ and $\eta = 1$, for $1 \le j \le nM$ we have
\begin{equation}\label{eq:R_interp}
 \|P_j(\theta)\|_4
 =\! \|P_j(\theta)\|_4^{2\beta} \|P_j(\theta)\|_4^{1 - 2\beta}
 \le\! C \big(s_j^{1-\alpha}\big)^{2\beta} \big(h_n s_j^{-\alpha}\big)^{1 - 2\beta}
 \!= C h_n^{1 - 2\beta} s_j^{2\beta - \alpha}.
\end{equation}
Since $P_0(\theta) = 0$, we have $V_{i,0}(\theta) = 0$. Moreover, each block $V_{i,j}(\theta)$ is $\mathcal{G}_j$-measurable, which implies $\operatorname{div}_{\bm{\xi}} \bm{V}_i(\theta) = 0$. Applying \eqref{eq:seminorm}, H\"older's inequality, the boundedness of $Dg_\nu$, \eqref{eq:P_bound}, \eqref{eq:rows}, \eqref{eq:R_interp}, and Lemma~\ref{lem:mesh}\textup{(i)} with starting index $0$, $\gamma = 1 - 2\beta \in (0,1)$, and $\sigma = 2\beta - \alpha > -1$, we obtain
\begin{align}
 \tnorm{\bm{V}_i(\theta)}
 &= \max_{0 \le i' \le \ell \le nM} \big\|\big(\nabla_{\bm{\xi}} Z_{i'}^\ell(\theta)\big) \bm{V}_i(\theta)^\top\big\|_2 \label{eq:H_term2}\\*
 &\le C \max_{0 \le i' \le \ell \le nM} \sum_{j=1}^{\min\{i,i'\}-1} \|\nabla_{\xi_j} Z_{i'}^\ell(\theta)\|_4 \sqrt{\delta_j} B_{ij}(\theta) \|P_j(\theta)\|_4 \notag\\*
 &\le C h_n^{1 - 2\beta} \max_{0 \le i' \le nM}
 \sum_{j=1}^{\min\{i,i'\}-1} \delta_j (s_{i'} - s_j)^{-\beta} (s_i - s_j)^{-\beta} s_j^{2\beta - \alpha} \notag\\*
 &\le C h_n^{1 - 2\beta} \max_{0 \le i' \le nM}
 \sum_{j=1}^{\min\{i,i'\}-1} \delta_j (s_{\min\{i,i'\}} - s_j)^{-2\beta} s_j^{2\beta - \alpha} \notag\\*
 &\le C h_n^{1 - 2\beta} \max_{0 \le i' \le nM} s_{\min\{i,i'\}}^{1 - \alpha}
 \le C' h_n^{1 - 2\beta}. \notag
\end{align}
Combining \eqref{eq:H_def}, \eqref{eq:H_term1}, \eqref{eq:H_term3}, and \eqref{eq:H_term2} yields \eqref{eq:H_bound}.
\end{proof}

\begin{proof}[Proof of Theorem~\ref{thm:main}]
Combining \eqref{eq:dbound} with Lemma~\ref{lem:Z_mom}, Proposition~\ref{prop:rem}, \eqref{eq:P_nM_bound} and Lemma~\ref{lem:H_bound} yields, uniformly in $M$ and $\theta$,
\begin{equation*}
 \left|\frac{\dd}{\dd\theta}\E[\varphi(Z_{nM}(\theta))]\right|
 \le C\Big(\|P_{nM}(\theta)\|_4+\max_{0\le i\le nM}\tnorm{\bm H_i(\theta)}\Big)
 \le C(h_nt_n^{1-2\alpha}+h_n^{1-2\beta}).
\end{equation*}
By \eqref{eq:weak_limit} the same bound holds for the weak error at $t_n$.
Applying $h_n \le r t_n / n$ from \eqref{eq:coarse_steps} yields \eqref{eq:gpoint}, and setting $n = N$, where $t_N = T$, gives \eqref{eq:terminal}.
\end{proof}

\section*{Acknowledgements}
\addcontentsline{toc}{section}{Acknowledgements}
This work is supported by the National Natural Science Foundation of China
(Grant Nos.~12671472, 12401547, 12471391, and~12201228), the Yunnan Fundamental
Research Project (Grant No.~202501AU070074), and the Fundamental Research Funds
for the Central Universities (Grant No.~2026BRSXB006).

\clearpage
\phantomsection
\pdfbookmark[1]{References}{references}

\clearpage
\appendix
\titleformat{\section}{\normalfont\Large\bfseries}
  {\appendixname~\thesection}{0.75em}{}

\section{Proofs of auxiliary results}\label{app:proofs}

\begin{proof}[Proof of Lemma~\ref{lem:inc_alg}]
Fix $i$ and $\theta$. We prove by induction on $\eta=0,1/J,\ldots,1$ that
\begin{equation*}
 R_{ij}^{(\eta)}(\theta)+\bm{K}_{ij}^{(\eta)}(\theta)\cdot\bm{\xi}
 =Z_i(\theta)-Z_j(\theta),\qquad 0\le j<i.
\end{equation*}
The case $\eta=0$ follows from \eqref{eq:sys} and \eqref{eq:inc_init}.

Assume the identity holds at level $\eta$ for all $j<i$. Set $\eta':=\eta+1/J$ and expand
$R_{ij}^{(\eta')}(\theta)+\bm{K}_{ij}^{(\eta')}(\theta)\cdot\bm{\xi}$ using \eqref{eq:update}.
Since $(F\bm{K})\cdot\bm{\xi}=F(\bm{K}\cdot\bm{\xi})$, the factor multiplying $A_{ik}(\theta)-A_{jk}(\theta)$ for each $k<i$ is
\begin{align*}
 &f(Z_i(\theta))-F(Z_k(\theta),Z_i(\theta))
 \big(R_{ik}^{(\eta)}(\theta)+\bm{K}_{ik}^{(\eta)}(\theta)\cdot\bm{\xi}\big)\\*
 &\quad=f(Z_i(\theta))-F(Z_k(\theta),Z_i(\theta))\big(Z_i(\theta)-Z_k(\theta)\big)
 =f(Z_k(\theta)).
\end{align*}
The first equality uses the induction hypothesis for $(i,k)$ and the second uses the secant identity following \eqref{eq:secant}.
Multiply this identity by $A_{ik}(\theta)-A_{jk}(\theta)$ and sum over $0\le k<i$. Adding $\bm{K}_{ij}^{(0)}(\theta)\cdot\bm{\xi}$ to both sides and using \eqref{eq:update} gives
\begin{align*}
 R_{ij}^{(\eta')}(\theta)+\bm{K}_{ij}^{(\eta')}(\theta)\cdot\bm{\xi}
 &=\sum_{k=0}^{i-1}\big[A_{ik}(\theta)-A_{jk}(\theta)\big]f(Z_k(\theta))
 +\bm{K}_{ij}^{(0)}(\theta)\cdot\bm{\xi}\\*
 &=R_{ij}^{(0)}(\theta)+\bm{K}_{ij}^{(0)}(\theta)\cdot\bm{\xi}
 =Z_i(\theta)-Z_j(\theta),
\end{align*}
where we used \eqref{eq:inc_init} and the case $\eta=0$. Taking $\eta=1$ gives \eqref{eq:inc_def}.

For $\ell\ge i$, $K_{ij,\ell}^{(0)}(\theta)=0$ by zero extension. The recursion \eqref{eq:update} preserves these zeros at every level.
All factors are $\mathcal{G}_i$-measurable since only states up to $i$ occur. The stated $C^1$ regularity and polynomial growth follow by induction from the bounds before \eqref{eq:diff_exp} and the boundedness of $F$ and its first derivatives.
\end{proof}

\begin{proof}[Proof of Lemma~\ref{lem:mesh}]
The step ratio bound \eqref{eq:steps} verifies condition~(AF)(iii) of \cite{GT}. Thus \textup{(i)} follows from \cite[Lemma~2.1]{GT} with exponents $\gamma$ and $1+\sigma$.

For \textup{(ii)}, set $L_\kappa:=\max_{j<i\le nM} e^{-\kappa(s_i-s_j)}(s_i-s_j)^{-\sigma}z_i$ for $\kappa>0$.
Multiplying \eqref{eq:gr_hyp} by $e^{-\kappa(s_i-s_j)}(s_i-s_j)^{-\sigma}$ and using $e^{-\kappa y}\le C(\kappa y)^{-\gamma/2}$ for $y>0$, we obtain $L_\kappa\le b+C(T/\kappa)^{\gamma/2}L_\kappa$ by \textup{(i)} with $\gamma/2$ in place of $\gamma$.
Choosing $\kappa$ so that $C(T/\kappa)^{\gamma/2}\le 1/2$ gives $L_\kappa\le 2b$, hence $z_i\le 2e^{\kappa T}b(s_i-s_j)^\sigma$.
\end{proof}

\begin{proof}[Proof of Lemma~\ref{lem:Z_mom}]
Fix $1 \le i \le nM$. Applying Minkowski's inequality and the Burkholder--Davis--Gundy (BDG) inequality to \eqref{eq:sys} gives
\begin{equation*}
 \|Z_i(\theta)\|_p \le |x_0| + \sum_{k=0}^{i-1} A_{ik}(\theta) \|f(Z_k(\theta))\|_p
 + C_p \Big(\sum_{k=0}^{i-1} \delta_k B_{ik}(\theta)^2 \|g(Z_k(\theta))\|_p^2\Big)^{1/2}.
\end{equation*}
Squaring both sides, applying the Cauchy--Schwarz inequality with weights $A_{ik}(\theta)$ to the drift sum, and using \eqref{eq:rows} and the linear growth of $f$ and $g$, we obtain
\begin{equation*}
 \|Z_i(\theta)\|_p^2
 \le C_p + C_p \sum_{k=0}^{i-1} \big(A_{ik}(\theta) + \delta_k B_{ik}(\theta)^2\big) \big(1 + \|Z_k(\theta)\|_p^2\big).
\end{equation*}
The right-hand side of \eqref{eq:merge} sums to at most $CT^{\gamma_*}/\gamma_*$ over $k<i$. Thus
\begin{equation*}
 \|Z_i(\theta)\|_p^2
 \le C_p + C_p \sum_{k=1}^{i-1} \delta_k (s_i - s_k)^{\gamma_* - 1} \|Z_k(\theta)\|_p^2,
 \qquad 1 \le i \le nM.
\end{equation*}
Applying Lemma~\ref{lem:mesh}\textup{(ii)} with $j = 0$, $\sigma = 0$, and $\gamma=\gamma_*$ yields \eqref{eq:Z_mom}.

For \eqref{eq:Z_strong}, we apply the argument for \eqref{eq:Z_mom} to $x(s_i)-Z_i(1)$, using the $L^p(\Omega)$-H\"older continuity of $x$ with exponent $\min\{1-\alpha,1/2-\beta\}$ \cite[Theorem~2.6]{LHH}. On the graded mesh, the left-endpoint approximation to $(s_i-\cdot)^{-\beta}$ has $L^2(0,s_i)$ error $\mathcal{O}(\delta_{nM-1}^{1/2-\beta})$ by monotonicity. See \cite[proof of Theorem~2.8]{LHH} for the corresponding argument on uniform meshes.
\end{proof}

\begin{proof}[Proof of Lemma~\ref{lem:P}]
Fix $0 \le j < i \le \ell \le nM$. Substituting \eqref{eq:Lambda} into \eqref{eq:gradZ} gives
\begin{align*}
 \nabla_{\xi_j} Z_i^\ell(\theta)
 &= \sqrt{\delta_j} B_{\ell j}(\theta) g(Z_j(\theta))
 + \sum_{k=j+1}^{i-1} A_{\ell k}(\theta) Df(Z_k(\theta)) \nabla_{\xi_j} Z_k(\theta) \\*
 &\quad + \sum_{k=j+1}^{i-1} \sqrt{\delta_k} B_{\ell k}(\theta)
 \sum_{\nu=1}^m \xi_{k,\nu} Dg_\nu(Z_k(\theta)) \nabla_{\xi_j} Z_k(\theta).
\end{align*}
Since $Z_k(\theta)$ and $\nabla_{\xi_j} Z_k(\theta)$ are $\mathcal{G}_k$-measurable, the summands of the second sum are $\{\mathcal{G}_{k+1}\}$-martingale differences. Applying Minkowski's inequality to the first sum, the BDG inequality to the second sum, and using \eqref{eq:Z_mom}, the linear growth of $g$, and the boundedness of $Df$ and $Dg_\nu$, we obtain
\begin{align}
 \|\nabla_{\xi_j} Z_i^\ell(\theta)\|_4
 &\le C \sqrt{\delta_j} B_{\ell j}(\theta)
 + C \sum_{k=j+1}^{i-1} A_{\ell k}(\theta) \|\nabla_{\xi_j} Z_k(\theta)\|_4 \label{eq:gradZ_4}\\*
 &\quad + C \Big(\sum_{k=j+1}^{i-1} \delta_k B_{\ell k}(\theta)^2 \|\nabla_{\xi_j} Z_k(\theta)\|_4^2\Big)^{1/2}. \notag
\end{align}
Because $s_\ell - s_j \ge s_i - s_j$ and $s_\ell - s_k \ge s_i - s_k$, \eqref{eq:rows} yields
\begin{equation*}
 B_{\ell j}(\theta) \le C (s_i - s_j)^{-\beta}, \quad
 A_{\ell k}(\theta) \le C \delta_k (s_i - s_k)^{-\alpha}, \quad
 B_{\ell k}(\theta) \le C (s_i - s_k)^{-\beta}.
\end{equation*}
Squaring \eqref{eq:gradZ_4}, applying the Cauchy--Schwarz inequality with weights $A_{\ell k}(\theta)$ to the first sum, and using \eqref{eq:merge}, we deduce that
\begin{equation}\label{eq:gradZ_sq}
 \|\nabla_{\xi_j} Z_i^\ell(\theta)\|_4^2
 \le C \delta_j (s_i - s_j)^{-2\beta}
 + C \sum_{k=j+1}^{i-1} \delta_k (s_i - s_k)^{\gamma_* - 1} \|\nabla_{\xi_j} Z_k(\theta)\|_4^2,
\end{equation}
where $\gamma_*$ is given in \eqref{eq:merge}. For $\ell = i$, Lemma~\ref{lem:mesh}\textup{(ii)} with $\gamma = \gamma_*$ and $\sigma = -2\beta > -1$ yields \eqref{eq:P_bound}. For $\ell > i$, inserting the case $\ell = i$ of \eqref{eq:P_bound} into \eqref{eq:gradZ_sq} and applying Lemma~\ref{lem:mesh}\textup{(i)} together with $s_i - s_j \le T$ gives
\begin{align*}
 \|\nabla_{\xi_j} Z_i^\ell(\theta)\|_4^2
 &\le C \delta_j (s_i - s_j)^{-2\beta}
 + C \delta_j \sum_{k=j+1}^{i-1} \delta_k (s_i - s_k)^{\gamma_* - 1} (s_k - s_j)^{-2\beta} \\*
 &\le C \delta_j (s_i - s_j)^{-2\beta} + C \delta_j (s_i - s_j)^{\gamma_* - 2\beta}
 \le C \delta_j (s_i - s_j)^{-2\beta},
\end{align*}
which completes the proof.
\end{proof}

For the proofs of Lemmas~\ref{lem:weights_pt} and~\ref{lem:weights}, we use the notation of Section~\ref{subsec:drift_rem}. In case~\textup{(i)}, we compare the fine and coarse weights at $i$, with $s_*:=s_i$ and $\tau:=h_n$. In case~\textup{(ii)}, we compare the interpolated weights at $i$ and $j$, with $s_*:=s_j$ and $\tau:=s_i-s_j+h_n$. In both cases $\widehat{s}_*$ denotes the coarse node at or immediately to the left of $s_*$.

\begin{proof}[Proof of Lemma~\ref{lem:weights_pt}]
Fix $k \ge 0$ with $s_k < s_*$. If $s_* - s_k \le 4\tau$, then $\min\{1, \tau/(s_* - s_k)\} \ge 1/4$, and \eqref{eq:row_diff_pt} follows from \eqref{eq:rows}, because $|\Delta A_k|$ and $|\Delta B_k|$ are bounded by the sum of the two weights they compare, and \eqref{eq:rows} bounds these weights by $C \delta_k (s_* - s_k)^{-\alpha}$ and $C (s_* - s_k)^{-\beta}$, respectively.

If $s_* - s_k > 4\tau$, then $\widehat{s}_* > s_* - h_n$, $\widehat{s}_k \le s_k$, and $h_n \le \tau$ give $\widehat{s}_* - \widehat{s}_k > s_* - s_k - h_n \ge s_* - s_k - \tau > 3\tau$. Let $\ell := \lfloor k/M \rfloor$, so that $s_k \in [t_\ell, t_{\ell+1})$ and $\widehat{s}_k = t_\ell$. Then $\widehat{s}_k < t_{\ell+1} = \widehat{s}_k + h_{\ell+1} < \widehat{s}_* \le \widehat{s}_i$, so that
\begin{align*}
 A_{ik}(1) &= \delta_k \int_0^1 (s_i - s_k - v\delta_k)^{-\alpha} \dd v, &
 A_{ik}(0) &= \delta_k \int_0^1 (\widehat{s}_i - \widehat{s}_k - v h_{\ell+1})^{-\alpha} \dd v, \\*
 B_{ik}(1) &= (s_i - s_k)^{-\beta}, &
 B_{ik}(0) &= (\widehat{s}_i - \widehat{s}_k)^{-\beta},
\end{align*}
and the same identities hold with $j$ in place of $i$ in case~\textup{(ii)}. Since $s_{k+1} \le t_{\ell+1}$, $s_* \le s_i$, $\widehat{s}_* \le \widehat{s}_i$, and $s_* - s_k > 4\tau \ge 4h_n$, for all $v \in [0,1]$ we have
\begin{align*}
 \min\big\{s_* - s_k - v\delta_k, \widehat{s}_* - \widehat{s}_k - v h_{\ell+1}\big\}
 &\ge \widehat{s}_* - t_{\ell+1}
 = \widehat{s}_* - \widehat{s}_k - h_{\ell+1} \\*
 &> s_* - s_k - 2h_n
 > \frac{s_* - s_k}{2}.
\end{align*}
Moreover, since $s_k + v\delta_k, \widehat{s}_k + v h_{\ell+1} \in [t_\ell, t_{\ell+1}]$ for all $v \in [0,1]$,
\begin{align*}
 \big|(s_i - s_k - v\delta_k) - (\widehat{s}_i - \widehat{s}_k - v h_{\ell+1})\big|
 &\le (s_i - \widehat{s}_i) + h_{\ell+1} \le 2h_n = 2\tau
 && \text{in case~\textup{(i)},} \\*
 0 \le s_i - s_j \le \tau, \qquad
 0 \le \widehat{s}_i - \widehat{s}_j &< s_i - s_j + h_n = \tau
 && \text{in case~\textup{(ii)}.}
\end{align*}
By the mean value theorem, $|u_1^{-\gamma} - u_2^{-\gamma}| \le \gamma ((s_* - s_k)/2)^{-\gamma-1} |u_1 - u_2|$ for all $u_1, u_2 \ge (s_* - s_k)/2$ and $\gamma \in \{\alpha, \beta\}$. Applying this inequality together with the preceding three displays yields
\begin{align*}
 |\Delta A_k|
 &\le \delta_k \int_0^1 \alpha \Big(\frac{s_* - s_k}{2}\Big)^{-\alpha-1} (2\tau) \dd v
 \le C \delta_k \tau (s_* - s_k)^{-\alpha-1}, \\*
 |\Delta B_k|
 &\le \beta \Big(\frac{s_* - s_k}{2}\Big)^{-\beta-1} (2\tau)
 \le C \tau (s_* - s_k)^{-\beta-1}.
\end{align*}
\end{proof}

\begin{proof}[Proof of Lemma~\ref{lem:weights}]
Recall from Lemma~\ref{lem:weights_pt} that $s_* = s_i$ in case~\textup{(i)} and $s_* = s_j$ in case~\textup{(ii)}. To prove \eqref{eq:dw}, consider first the terms with $s_k < s_*$. Using \eqref{eq:row_diff_pt} and $s_i - s_k + h_n = (s_* - s_k) + \tau$, we obtain
\begin{equation}\label{eq:dw_step1}
 \sum_{s_k < s_*} |\Delta A_k| (s_i - s_k + h_n)^\eta
 \le C \sum_{s_k < s_*} \delta_k (s_* - s_k)^{-\alpha} \min\!\Big\{1, \frac{\tau}{s_* - s_k}\Big\} (s_* - s_k + \tau)^\eta.
\end{equation}
To bound the factor $\min\{1, \tau/u\}(u + \tau)^\eta$ for $u > 0$, note that
\begin{align*}
 (u + \tau)^\eta &\le (2\tau)^\eta \le 2\tau^\eta \Big(\frac{\tau}{u}\Big)^{\eta' - \eta} = 2\tau^{\eta'} u^{\eta - \eta'}, && u \le \tau, \\*
 \frac{\tau}{u} (u + \tau)^\eta &\le \frac{\tau}{u} (2u)^\eta \le 2\tau^{\eta'} u^{\eta - \eta'} \Big(\frac{\tau}{u}\Big)^{1 - \eta'} \le 2\tau^{\eta'} u^{\eta - \eta'}, && u > \tau,
\end{align*}
and hence $\min\{1, \tau/u\}(u + \tau)^\eta \le 2\tau^{\eta'} u^{\eta - \eta'}$ for all $u > 0$. Substituting this bound with $u = s_* - s_k$ into \eqref{eq:dw_step1} and using $-1 < -\alpha + \eta - \eta' < 0$ and $s_* \le s_i$ yield
\begin{align}
 \sum_{s_k < s_*} |\Delta A_k| (s_i - s_k + h_n)^\eta
 &\le C \tau^{\eta'} \sum_{s_k < s_*} \delta_k (s_* - s_k)^{-\alpha + \eta - \eta'} \label{eq:dw_main}\\*
 &\le C \tau^{\eta'} \sum_{s_k < s_*} \int_{s_k}^{s_{k+1}} (s_* - s)^{-\alpha + \eta - \eta'} \dd s \notag\\*
 &= C \tau^{\eta'} \int_0^{s_*} u^{-\alpha + \eta - \eta'} \dd u
 \le C \tau^{\eta'} s_i^{1 - \alpha + \eta - \eta'}. \notag
\end{align}
This proves \eqref{eq:dw} in case~\textup{(i)}. In case~\textup{(ii)}, the remaining terms $j \le k < i$ satisfy $\Delta A_k = A_{ik}(\theta)$ and $s_i - s_k + h_n \le s_i - s_j + h_n = \tau$. By \eqref{eq:rows}, $s_i - s_j \le \min\{s_i, \tau\}$, and $0 \le \eta' - \eta < 1 - \alpha$,
\begin{align*}
 \sum_{k=j}^{i-1} |\Delta A_k| (s_i - s_k + h_n)^\eta
 &\le C \tau^\eta \sum_{k=j}^{i-1} \delta_k (s_i - s_k)^{-\alpha}
 \le C \tau^\eta \int_{s_j}^{s_i} (s_i - s)^{-\alpha} \dd s \\*
 &= C \tau^\eta (s_i - s_j)^{\eta' - \eta} (s_i - s_j)^{1 - \alpha + \eta - \eta'}
 \le C \tau^{\eta'} s_i^{1 - \alpha + \eta - \eta'},
\end{align*}
which together with \eqref{eq:dw_main} proves \eqref{eq:dw} in case~\textup{(ii)}.

To prove \eqref{eq:mass}, direct summation gives $\sum_{k=0}^{i-1} A_{ik}(1) = \int_0^{s_i} (s_i - u)^{-\alpha} \dd u = s_i^{1-\alpha}/(1-\alpha)$ and $\sum_{k=0}^{i-1} A_{ik}(0) = \int_0^{\widehat{s}_i} (\widehat{s}_i - u)^{-\alpha} \dd u = \widehat{s}_i^{1-\alpha}/(1-\alpha)$, and hence
\begin{align}
 \sum_{k=0}^{i-1} \dot{A}_{ik}
 &= \frac{s_i^{1-\alpha} - \widehat{s}_i^{1-\alpha}}{1-\alpha}, \label{eq:mass_id}\\*
 \sum_{k=0}^{i-1} \big[A_{ik}(\theta) - A_{jk}(\theta)\big]
 &= \frac{\theta\big(s_i^{1-\alpha} - s_j^{1-\alpha}\big) + (1-\theta)\big(\widehat{s}_i^{1-\alpha} - \widehat{s}_j^{1-\alpha}\big)}{1-\alpha}. \notag
\end{align}
By $\widehat{s}_i > s_i - h_n$, together with $\widehat{s}_j > s_j - h_n = s_i - \tau$ in case~\textup{(ii)}, the pair $(u,v) = (s_i, \widehat{s}_i)$ in case~\textup{(i)} and each pair $(u,v) \in \{(s_i, s_j), (\widehat{s}_i, \widehat{s}_j)\}$ in case~\textup{(ii)} satisfy $\max\{0, s_i - \tau\} \le v \le u \le s_i$ and $0 \le u - v \le \tau$. If $\tau \ge s_i/2$, then
\begin{equation*}
 0 \le u^{1-\alpha} - v^{1-\alpha} \le s_i^{1-\alpha} = s_i^\eta s_i^{1-\alpha-\eta} \le (2\tau)^\eta s_i^{1-\alpha-\eta} = 2^\eta \tau^\eta s_i^{1-\alpha-\eta}.
\end{equation*}
If $\tau < s_i/2$, then $u \ge v \ge s_i - \tau > s_i/2$, and the mean value theorem together with $\tau/s_i < 1/2$ and $1 - \eta \ge 0$ yields
\begin{align*}
 0 &\le u^{1-\alpha} - v^{1-\alpha}
 \le (1-\alpha)\Big(\frac{s_i}{2}\Big)^{-\alpha}(u - v)
 \le C \tau s_i^{-\alpha} \\*
 &= C \tau^\eta s_i^{1-\alpha-\eta} \Big(\frac{\tau}{s_i}\Big)^{1-\eta}
 \le C \tau^\eta s_i^{1-\alpha-\eta}.
\end{align*}
Substituting these bounds into \eqref{eq:mass_id} gives \eqref{eq:mass}.

To prove \eqref{eq:bw}, note that the sum is empty if $i' = 0$. For $1 \le i' \le nM$, consider first $k \ge 0$ with $s_k < \min\{s_*, s_{i'}\}$, for which both $s_* - s_k$ and $s_{i'} - s_k$ are at least $\min\{s_*, s_{i'}\} - s_k > 0$. Since $2\beta \in (0,1)$ and the functions $u \mapsto u^{-\beta}$ and $u \mapsto u^{-\beta}\min\{1, \tau/u\}$ are decreasing on $(0,\infty)$, it follows from \eqref{eq:row_diff_pt} that
\begin{align}
 &\sum_{s_k < \min\{s_*, s_{i'}\}} \delta_k |\Delta B_k| (s_{i'} - s_k)^{-\beta} \label{eq:bw_main}\\*
 &\qquad \le C \sum_{s_k < \min\{s_*, s_{i'}\}} \delta_k (s_* - s_k)^{-\beta} \min\!\Big\{1, \frac{\tau}{s_* - s_k}\Big\} (s_{i'} - s_k)^{-\beta} \notag\\*
 &\qquad \le C \sum_{s_k < \min\{s_*, s_{i'}\}} \delta_k \big(\min\{s_*, s_{i'}\} - s_k\big)^{-2\beta} \min\!\Big\{1, \frac{\tau}{\min\{s_*, s_{i'}\} - s_k}\Big\} \notag\\*
 &\qquad \le C \int_0^{\min\{s_*, s_{i'}\}} u^{-2\beta} \min\!\Big\{1, \frac{\tau}{u}\Big\} \dd u \notag\\*
 &\qquad \le C \int_0^\tau u^{-2\beta} \dd u + C \tau \int_\tau^\infty u^{-2\beta - 1} \dd u
 = C \tau^{1 - 2\beta}. \notag
\end{align}
This proves \eqref{eq:bw} in case~\textup{(i)}. In case~\textup{(ii)}, the remaining sum is empty if $i'\le j$. For $i'>j$, the remaining terms $j \le k < \min\{i,i'\}$ have $\Delta B_k = B_{ik}(\theta)$, and both $s_i - s_k$ and $s_{i'} - s_k$ are at least $s_{\min\{i,i'\}} - s_k$. By \eqref{eq:rows} and $s_{\min\{i,i'\}} - s_j \le s_i - s_j \le \tau$,
\begin{align*}
 &\sum_{k=j}^{\min\{i,i'\}-1} \delta_k |\Delta B_k| (s_{i'} - s_k)^{-\beta}
 \le C \sum_{k=j}^{\min\{i,i'\}-1} \delta_k (s_{\min\{i,i'\}} - s_k)^{-2\beta} \\*
 &\quad \le C \int_{s_j}^{s_{\min\{i,i'\}}} (s_{\min\{i,i'\}} - s)^{-2\beta} \dd s
 = C (s_{\min\{i,i'\}} - s_j)^{1 - 2\beta}
 \le C \tau^{1 - 2\beta},
\end{align*}
which together with \eqref{eq:bw_main} proves \eqref{eq:bw} in case~\textup{(ii)}.
\end{proof}

\begin{proof}[Proof of Lemma~\ref{lem:row_ops}]
(i) {\thickmuskip=3mu plus 2mu minus 1mu\relax Write $\bm{K} = \{K_k\}_{k=0}^{nM-1}$. For $0 \le i' \le \ell \le nM$, since $(F(Z_i(\theta), Z_j(\theta)) \bm{K})_k = F(Z_i(\theta), Z_j(\theta)) K_k$ and $|F| \le \|Df\|_\infty$ by \eqref{eq:secant}, we have}
\begin{align}
 \big\|\big(\nabla_{\bm{\xi}} Z_{i'}^\ell(\theta)\big)\big(F(Z_i(\theta), Z_j(\theta)) \bm{K}\big)^\top\big\|_2
 &= \big\|\big(\nabla_{\bm{\xi}} Z_{i'}^\ell(\theta)\big) \bm{K}^\top F(Z_i(\theta), Z_j(\theta))^\top\big\|_2 \label{eq:prod_part1}\\*
 &\le C \big\|\big(\nabla_{\bm{\xi}} Z_{i'}^\ell(\theta)\big) \bm{K}^\top\big\|_2. \notag
\end{align}
By the product and chain rules, for $1 \le a \le d$,
\begin{align*}
 \big(\operatorname{div}_{\bm{\xi}}(F(Z_i(\theta), Z_j(\theta)) \bm{K})\big)_a
 &= \big(F(Z_i(\theta), Z_j(\theta)) \operatorname{div}_{\bm{\xi}} \bm{K}\big)_a \\*
 &\quad + \sum_{b,b'=1}^d \partial_{z_b} F_{a b'}(Z_i(\theta), Z_j(\theta)) \big((\nabla_{\bm{\xi}} Z_i(\theta)) \bm{K}^\top\big)_{b b'} \\*
 &\quad + \sum_{b,b'=1}^d \partial_{z'_b} F_{a b'}(Z_i(\theta), Z_j(\theta)) \big((\nabla_{\bm{\xi}} Z_j(\theta)) \bm{K}^\top\big)_{b b'},
\end{align*}
where $F_{a b'}(z, z')$ denotes the $(a, b')$-entry of the $d \times d$ matrix $F(z, z')$ in \eqref{eq:secant}. Since $|\partial_{z_b} F_{a b'}| + |\partial_{z'_b} F_{a b'}| \le \|D^2 f\|_\infty$, taking $L^2(\Omega)$ norms yields
\begin{align*}
 &\lVert\operatorname{div}_{\bm{\xi}}(F(Z_i(\theta), Z_j(\theta)) \bm{K})\rVert_2 \\*
 &\quad \le C\Big(\lVert\operatorname{div}_{\bm{\xi}} \bm{K}\rVert_2
 + \big\|(\nabla_{\bm{\xi}} Z_i(\theta)) \bm{K}^\top\big\|_2
 + \big\|(\nabla_{\bm{\xi}} Z_j(\theta)) \bm{K}^\top\big\|_2\Big)
 \le C \tnorm{\bm{K}},
\end{align*}
which together with \eqref{eq:prod_part1} proves \eqref{eq:product}.

(ii) Set $\bm{K} := \{\sqrt{\delta_k} \Delta B_k g(Z_k(\theta))\}_{k=0}^{i-1}$. Since $Z_k(\theta)$ is $\mathcal{G}_k$-measurable, the $k$-th entry of $\bm{K}$ does not depend on $\xi_k$, which implies $\operatorname{div}_{\bm{\xi}} \bm{K} = 0$. By \eqref{eq:seminorm}, it suffices to bound $\|(\nabla_{\bm{\xi}} Z_{i'}^\ell(\theta)) \bm{K}^\top\|_2$ for $0 \le i' \le \ell \le nM$. H\"older's inequality, \eqref{eq:P_bound}, \eqref{eq:Z_mom}, and \eqref{eq:bw} yield
\begin{align*}
 \big\|\big(\nabla_{\bm{\xi}} Z_{i'}^\ell(\theta)\big) \bm{K}^\top\big\|_2
 &\le \sum_{k=0}^{\min\{i,i'\}-1} \|\nabla_{\xi_k} Z_{i'}^\ell(\theta)\|_4 \sqrt{\delta_k} |\Delta B_k| \|g(Z_k(\theta))\|_4 \\*
 &\le C \sum_{k=0}^{\min\{i,i'\}-1} \delta_k |\Delta B_k| (s_{i'} - s_k)^{-\beta}
 \le C \tau^{1 - 2\beta}.
\end{align*}
\end{proof}


\begingroup
\small
\begin{thebibliography}{99}

\bibitem{AK}
\textsc{A.~Alfonsi and A.~Kebaier},
\emph{Approximation of stochastic Volterra equations with kernels of completely monotone type},
Math. Comp., 93 (2024), pp.~643--677.
\href{https://doi.org/10.1090/mcom/3911}{doi:\ 10.1090/mcom/3911}.

\bibitem{BFFG}
\textsc{C.~Bayer, P.~K.~Friz, M.~Fukasawa, J.~Gatheral, A.~Jacquier, and M.~Rosenbaum},
\emph{Rough Volatility},
SIAM, Philadelphia, PA, 2023.
\href{https://doi.org/10.1137/1.9781611977783}{doi:\ 10.1137/1.9781611977783}.

\bibitem{BFN}
\textsc{C.~Bayer, M.~Fukasawa, and S.~Nakahara},
\emph{Short communication: On the weak convergence rate in the discretization of rough volatility models},
SIAM J. Financial Math., 13 (2022), pp.~SC66--SC73.
\href{https://doi.org/10.1137/22M1482871}{doi:\ 10.1137/22M1482871}.

\bibitem{BHT}
\textsc{C.~Bayer, E.~J.~Hall, and R.~Tempone},
\emph{Weak error rates for option pricing under linear rough volatility},
Int. J. Theor. Appl. Finance, 25 (2022), 2250029.
\href{https://doi.org/10.1142/S0219024922500297}{doi:\ 10.1142/S0219024922500297}.

\bibitem{BLP}
\textsc{M.~Bennedsen, A.~Lunde, and M.~S.~Pakkanen},
\emph{Hybrid scheme for Brownian semistationary processes},
Finance Stoch., 21 (2017), pp.~931--965.
\href{https://doi.org/10.1007/s00780-017-0335-5}{doi:\ 10.1007/s00780-017-0335-5}.

\bibitem{BJP}
\textsc{O.~Bonesini, A.~Jacquier, and A.~Pannier},
\emph{Rough volatility, path-dependent PDEs and weak rates of convergence},
arXiv preprint, 2023.
\href{https://arxiv.org/abs/2304.03042}{arXiv:\ 2304.03042}.

\bibitem{BF}
\textsc{P.~Bras and M.~Fukasawa},
\emph{Weak error rates for numerical schemes of nonsingular stochastic Volterra equations with application to stochastic volatility models},
SIAM J. Financial Math., 16 (2025), pp.~1--28.
\href{https://doi.org/10.1137/23M155671X}{doi:\ 10.1137/23M155671X}.

\bibitem{DHS}
\textsc{X.~Dai, J.~Hong, and D.~Sheng},
\emph{Error analysis of numerical methods on graded meshes for stochastic Volterra equations},
arXiv preprint, 2023.
\href{https://arxiv.org/abs/2308.16696v1}{arXiv:\ 2308.16696v1}.

\bibitem{ER}
\textsc{O.~El Euch and M.~Rosenbaum},
\emph{The characteristic function of rough Heston models},
Math. Finance, 29 (2019), pp.~3--38.
\href{https://doi.org/10.1111/mafi.12173}{doi:\ 10.1111/mafi.12173}.

\bibitem{FSW}
\textsc{P.~K.~Friz, W.~Salkeld, and T.~Wagenhofer},
\emph{Weak error estimates for rough volatility models},
Ann. Appl. Probab., 35 (2025), pp.~64--98.
\href{https://doi.org/10.1214/24-AAP2109}{doi:\ 10.1214/24-AAP2109}.

\bibitem{Gas}
\textsc{P.~Gassiat},
\emph{Weak error rates of numerical schemes for rough volatility},
SIAM J. Financial Math., 14 (2023), pp.~475--496.
\href{https://doi.org/10.1137/22M1485760}{doi:\ 10.1137/22M1485760}.

\bibitem{GT}
\textsc{E.~Gobet and P.~Turkedjiev},
\emph{Approximation of backward stochastic differential equations using Malliavin weights and least-squares regression},
Bernoulli, 22 (2016), pp.~530--562.
\href{https://doi.org/10.3150/14-BEJ667}{doi:\ 10.3150/14-BEJ667}.

\bibitem{HJMS}
\textsc{B.~Horvath, A.~Jacquier, A.~Muguruza, and A.~S{\o}jmark},
\emph{Functional central limit theorems for rough volatility},
Finance Stoch., 28 (2024), pp.~615--661.
\href{https://doi.org/10.1007/s00780-024-00533-5}{doi:\ 10.1007/s00780-024-00533-5}.

\bibitem{LHH}
\textsc{M.~Li, C.~Huang, and Y.~Hu},
\emph{Numerical methods for stochastic Volterra integral equations with weakly singular kernels},
IMA J. Numer. Anal., 42 (2022), pp.~2656--2683.
\href{https://doi.org/10.1093/imanum/drab047}{doi:\ 10.1093/imanum/drab047}.

\bibitem{LLL}
\textsc{L.~Li, J.-G.~Liu, and J.~Lu},
\emph{Fractional stochastic differential equations satisfying fluctuation-dissipation theorem},
J. Stat. Phys., 169 (2017), pp.~316--339.
\href{https://doi.org/10.1007/s10955-017-1866-z}{doi:\ 10.1007/s10955-017-1866-z}.

\bibitem{MN}
\textsc{S.~A.~McKinley and H.~D.~Nguyen},
\emph{Anomalous diffusion and the generalized Langevin equation},
SIAM J. Math. Anal., 50 (2018), pp.~5119--5160.
\href{https://doi.org/10.1137/17M115517X}{doi:\ 10.1137/17M115517X}.

\bibitem{Nualart}
\textsc{D.~Nualart},
\emph{The Malliavin Calculus and Related Topics}, 2nd ed.,
Springer, Berlin, 2006.
\href{https://doi.org/10.1007/3-540-28329-3}{doi:\ 10.1007/3-540-28329-3}.

\bibitem{RTY}
\textsc{A.~Richard, X.~Tan, and F.~Yang},
\emph{Discrete-time simulation of stochastic Volterra equations},
Stochastic Process. Appl., 141 (2021), pp.~109--138.
\href{https://doi.org/10.1016/j.spa.2021.07.003}{doi:\ 10.1016/j.spa.2021.07.003}.

\bibitem{VZ}
\textsc{F.~Viens and J.~Zhang},
\emph{A martingale approach for fractional Brownian motions and related path dependent PDEs},
Ann. Appl. Probab., 29 (2019), pp.~3489--3540.
\href{https://doi.org/10.1214/19-AAP1486}{doi:\ 10.1214/19-AAP1486}.

\end{thebibliography}
\endgroup
\end{document}